\documentclass[11pt]{amsart}
\usepackage[utf8]{inputenc}
\usepackage[T1]{fontenc}
\usepackage{amsmath,amssymb,amsthm}
\usepackage{enumitem}
\usepackage[margin=1.1in]{geometry}
\usepackage{xcolor}
\definecolor{dblue}{rgb}{0,0,0.55}
\usepackage[colorlinks=true,linkcolor=dblue,citecolor=dblue,urlcolor=dblue]{hyperref}
\hypersetup{hypertexnames=false}

\usepackage{titlesec}
\titleformat{\section}
      {\normalfont\Large\bfseries}
      {\thesection}{1em}{}

\titleformat{\subsection}
      {\normalfont\large\bfseries}
      {\thesubsection}{1em}{}  

\newtheorem{theorem}{Theorem}[section]
\newtheorem{maintheorem}{Theorem}

\newtheorem{proposition}[theorem]{Proposition}
\newtheorem{lemma}[theorem]{Lemma}
\newtheorem{corollary}[theorem]{Corollary}
\theoremstyle{definition}

\newtheorem{example}[theorem]{Example}
\newtheorem{remark}[theorem]{Remark}
\newtheorem{question}[theorem]{Question}

\newcommand{\K}{\mathbb K}
\newcommand{\Kb}{\overline{\mathbb K}}
\newcommand{\N}{\mathbb N}
\newcommand{\Ho}{H}
\newcommand{\E}{\mathsf E}
\newcommand{\tr}{\operatorname{tr}}
\newcommand{\spn}{\operatorname{span}}
\newcommand{\Ann}{\operatorname{Ann}}
\newcommand{\lc}{\operatorname{lc}}
\newcommand{\Idem}{\operatorname{Idem}_1}
\DeclareMathOperator{\lcm}{lcm}

\DeclareMathOperator{\Sym}{Sym}

\title[Principal and plenary train algebras]{Principal and plenary train algebras:\\
roots and idempotents}
\author{Dmitri Piontkovski}
\address{HSE University, 20 Myasnitskaya Str., Moscow 101000, Russia}
\email{dpiontkovski@hse.ru}
\author{Fouad Zitan}
\address{Laboratory of Algebra and its Applications, Faculty of Sciences, Abdelmalek Essaadi University, BP 2121, T\'etouan, Morocco}
\email{fzitan@uae.ac.ma}


\begin{document}

\begin{abstract}
Over an infinite field of characteristic different from 2, we resolve two longstanding conjectures on train algebras. The first, due to Holgate (1984) and Gutiérrez Fernández (2000), asks whether every finite-dimensional principal train algebra is plenary train. 
 The second conjecture, also due to Guti\'errez Fern\'andez, states 
 that every plenary train root 
 of a plenary and principal train algebra is either $1$ or a product of doubled principal train roots. 
  We disprove both conjectures, the second in characteristic $0$, by constructing five-dimensional counterexamples, and show that  $5$ is the smallest possible dimension in both cases. However, we prove that, if a principal and plenary train algebra admits a weight-one idempotent, then the second conjecture holds for it. 
In characteristic $0$, when $1$ is a simple plenary train root, we also describe the weight-one idempotents in terms of the plenary train polynomial. This extends a theorem of Behn and Hentzel. Our approach interprets the plenary powers of elements of weight one as iterates of a quadratic polynomial map $\Phi$. This map is a locally finite polynomial endomorphism in the sense of Furter and Maubach precisely when the algebra is plenary train. The positive result for the second conjecture follows by linearising $\Phi$ at a weight-one idempotent.
\end{abstract}

\maketitle

\section{Introduction}

Throughout, $\K$ is an infinite field of characteristic different from $2$. All algebras are commutative and finite-dimensional over $\K$, but not necessarily associative. A \emph{baric algebra} $(A,\omega)$ is an algebra together with a nonzero algebra homomorphism $\omega\colon A\to\K$, called the \emph{weight function}; the scalar $\omega(x)$ is the weight of $x$. We put $N=\ker\omega$ and $\Ho=\omega^{-1}(1)$.

The \emph{principal powers} of $x$ are defined recursively by $x^1=x$, $x^{k+1}=x^kx$, and the \emph{plenary powers} by $x^{[1]}=x, \ x^{[k+1]}=(x^{[k]})^2$. The two sequences already differ at the third term: $x^3=x^2x$, whereas $x^{[3]}=x^2x^2$.

The algebra $A$ is a \emph{principal train algebra} if there are $m\geq 1$ and constants $\gamma_i\in\K$ with
\begin{equation}\label{eq:T}
x^m+\gamma_1x^{m-1}+\dots+\gamma_{m-1}x=0\qquad\text{for every }x\in\Ho.\tag{T}
\end{equation}
Applying $\omega$ to (T), one sees that the polynomial $P(X)=X^m+\gamma_1X^{m-1}+\dots+\gamma_{m-1}X\in \K[X]$ satisfies $P(1)=0$. Hence $P$ is of the form $X(X-1)Q(X)$. We take an identity (T) of the smallest possible degree $m$, called the \emph{rank} of $A$. Then $P$ is the \emph{principal train polynomial} of $A$, and the roots of $Q$, lying in an algebraic closure $\Kb$ of $\K$, are its \emph{principal train roots}.

\medskip
\noindent Analogously, $A$ is a \emph{plenary train algebra} if there are $m\ge1$ and constants $c_1,\dots,c_m\in\K$ with
\begin{equation}\label{eq:PLT}
x^{[m+1]}+c_1x^{[m]}+\dots+c_{m-1}x^{[2]}+c_mx^{[1]}=0\qquad\text{for every }x\in\Ho.\tag{PLT}
\end{equation}
Let $x\in\Ho$. Since $x^{[k]}\in\Ho$ and $(x^{[k]})^{[j]}=x^{[k+j-1]}$, replacing $x$ by $x^{[k]}$ in \eqref{eq:PLT} gives 
\[x^{[k+m]}+c_1x^{[k+m-1]}+\dots+c_mx^{[k]}=0 \qquad (k\ge1).\]
This means that the sequence $(x^{[k]})_{k\ge1}$ satisfies the linear recurrence $C(\E)\,(x^{[k]})_{k\ge1}=0$. Here $C(T)=T^m+c_1T^{m-1}+\dots+c_m\in \K[T]$, and $\E$ is the shift $(s_k)\mapsto(s_{k+1})$. The monic polynomial $C$ of smallest degree with this property is the \emph{plenary train polynomial} $C_A$. Its roots in $\Kb$ are the \emph{plenary train roots}, and $1$ is always one of them.

\medskip
Both principal and plenary train algebras go back to Etherington \cite{Eth39,Eth41}. The relation between them has been studied by Holgate \cite{Hol84,Hol89}, Guti\'errez Fern\'andez \cite{GF00}, Labra--Suazo \cite{LS07}, Behn--Hentzel \cite{BH10} and Bayara--Coulibaly \cite{BC23,BC24}.

\medskip
The objective of this paper is to settle the following two conjectures.

\medskip
\noindent\textbf{Conjecture 1 (Holgate \cite[Th.~3]{Hol84}; Guti\'errez Fern\'andez \cite[Problem~1]{GF00}).} \emph{Every finite-dimensional principal train algebra is plenary train.}

\medskip
Holgate's proof of this statement \cite[Th.~3]{Hol84} relies on a corollary of his Theorem~1 \cite[p.~317]{Hol84}. This corollary asserts that every finite-dimensional monogenic principal train algebra is genetic. This assertion is false; it was disproved in \cite{PZ1}, where the gap in its proof is also identified. Thus, Conjecture~1 remained open. It is known to be true for genetic algebras \cite[Th.~4]{GF00}. Moreover, principal train algebras of dimension at most $4$ are genetic \cite[Theorem~A]{PZ1} (see Proposition~\ref{prop:dim4}). Hence the conjecture holds in these dimensions. We show, however, that it fails already in dimension $5$. More specifically:

\begin{maintheorem}[= Theorem~\ref{thm:A5eps} and Corollary~\ref{cor:optdim}]\label{thm:C}
For $\varepsilon\in\K$, the five-dimensional monogenic algebra $A_5(\varepsilon)$ of \cite{PZ1} is a train algebra in the sense of Lyubich with principal train polynomial $X^4(X-1)(X-\varepsilon)$, and  it is plenary train if and only if $2\varepsilon\in\{0,1\}$. Furthermore, 5 is the least dimension of a principal train algebra which is not plenary train.
\end{maintheorem}

The second conjecture, raised by Guti\'errez Fern\'andez \cite{GF00}, concerns the relationship between the principal train roots and the plenary train roots.
\medskip

\noindent\textbf{Conjecture 2 (Guti\'errez Fern\'andez \cite{GF00}).} \emph{Let $A$ be a principal train algebra which is also plenary train, with principal train polynomial $X(X-1)Q(X)$. Then every plenary train root of $A$ is a product of elements of $\{2\gamma:\ \gamma=1  \ \text{or} \ Q(\gamma)=0\}$ (the empty product being $1$).}

\medskip
Now let $A$ be a plenary train algebra with an idempotent $e$ of weight one. Guti\'errez Fern\'andez proved that every eigenvalue of $2L_e|_N$ is then a plenary train root \cite[Lemma~7 and Theorem~3]{GF00}. Labra and Suazo gave conditions on the coefficients of the plenary train equation which ensure the existence of such an idempotent in rank $4$ \cite{LS07}. Bayara and Coulibaly confirmed Conjecture~2 for backcrossing train algebras, that is, train algebras satisfying $(x^2-\omega(x)x)^2=0$ \cite[Theorem~4.9]{BC24} (see also \cite[Corollary~5.2]{BC23} for rank $4$). We prove that Conjecture~2 holds whenever $A$ has an idempotent of weight one, and that it fails without this assumption. The idempotent is the key. It lets us compare the plenary train roots with the eigenvalues of $L_e|_N$. Theorem~\ref{thm:B} makes this precise, and Conjecture~2 follows in this case.

\begin{maintheorem}[= Theorem~\ref{thm:roots}]\label{thm:B}
Let $A$ be a plenary train algebra with an idempotent $e$ of weight one, let $\rho_1,\dots,\rho_n$ be the eigenvalues of $L_e|_N$ and let $d=\max_k\deg\Phi^k$ (with $\Phi$ as in the Method below). Then every plenary train root of $A$ is equal to $1$ or to a product $(2\rho_1)^{a_1}\cdots(2\rho_n)^{a_n}$ with $1\le a_1+\dots+a_n\le d$. If $A$ is also a principal train algebra with principal train polynomial $X(X-1)Q(X)$, then every plenary train root is $1$ or a product of elements of $\{2\gamma:Q(\gamma)=0\}\cup\{1\}$.
\end{maintheorem}

It remains to show that the idempotent cannot be dropped. For this, we need a principal and plenary train algebra with no idempotent of weight one. Its plenary train roots must contradict Conjecture~2. The next theorem provides such an algebra.

\begin{maintheorem}[= Theorem~\ref{thm:A5h}]\label{thm:noidem}
The five-dimensional algebra $B_5$ of Section~\ref{sec:example} is a monogenic principal train algebra of rank $6$ with principal train polynomial $X(X-1)(X-\tfrac12)^4$, a train algebra in the sense of Lyubich, and a plenary train algebra, with no idempotent of weight one. Its plenary train polynomial\footnote{An exact computer calculation shows that this polynomial is $(T-1)^3(T^3-3T^2+7T-1)^2$ if $\operatorname{char}\K\ne43$.} divides $(T-1)^4(T^3-3T^2+7T-1)^2$ and has a root among those of $T^3-3T^2+7T-1$. If $\operatorname{char}\K=0$, none of these roots lies in $\{0\}\cup\{2^m:m\ge0\}$, so that $C_A$ has a root which is not a product of doubled roots of the principal train polynomial.
\end{maintheorem}

It turns out that dimension $5$ is again optimal, at least in characteristic $0$. Indeed, in this case,
Conjecture~2 also holds for every genetic algebra, even without an idempotent; this goes back essentially to Holgate \cite{Hol67,Hol84} (see Remark~\ref{rem:genetic}). Moreover, principal train algebras of dimension at most $4$ are genetic \cite[Theorem~A]{PZ1}.

In the other direction, we show that the plenary train roots control the existence of idempotents. This complements Theorem~\ref{thm:B}, which assumes that an idempotent exists. It gives a sufficient condition for this assumption to hold. Suppose that $1$ is a simple root of $C_A$, so that $C_A(T) = (T-1)C_1(T) $ with $C_1(1)\ne 0$. Put $\pi(T) = C_1(1)^{-1} C_1(T) = \sum_k\pi_k T^{k}$. Then every plenary sequence has a well-defined ``constant term'' $c(x)=\sum_k\pi_kx^{[k+1]}$.

\begin{maintheorem}[= Theorem~\ref{thm:existence}(iii)]\label{thm:D}
Assume $\operatorname{char}\K=0$. Let $A$ be a plenary train algebra such that $1$ is a simple root of $C_A$, and let $\mathcal R$ be the set of plenary train roots of $A$ different from $1$.\\
If $\lambda\mu\ne1$ for all $\lambda,\mu\in\mathcal R$, then $c(x)$ is an idempotent of weight one for every $x\in\Ho$.
\end{maintheorem}

\smallskip
Behn and Hentzel \cite{BH10} proved the existence of an idempotent when the products $\lambda_i\lambda_j$ of the nonzero plenary train roots are pairwise distinct. In rank $4$ with plenary train roots $1, \lambda, \mu$, their ``refined'' condition $(\lambda^2-1)(\mu^2-1)(\lambda\mu-1)\ne0$, due to Labra and Suazo \cite{LS07}, is exactly the hypothesis of Theorem~\ref{thm:D}. When $1$ is a multiple root of $C_A$, nothing can be said in terms of $C_A$ alone (Example~\ref{ex:multiple}).

Another conjecture of Guti\'errez Fern\'andez, the so-called Idempotent Conjecture \cite[Conjecture~1]{GF00}, asserts that a principal train algebra whose principal train roots are all different from $\frac12$ has an idempotent. A proof of this conjecture will be given in a separate manuscript, currently in preparation.

\medskip
\noindent\textbf{Method.} Our proofs start from a simple fact. The plenary powers of an element of weight one are obtained by iterating a polynomial map. To describe this map, fix an element $e\in\Ho$. Every element of weight one is $x=e+u$ with $u\in N$, and $(e+u)^2=e+\Phi(u)$, where $\Phi(u)=(e^2-e)+2eu+u^2$. Hence
\[
x^{[k+1]}=e+\Phi^{k}(u).
\]
In other words, the plenary powers are the iterates of the quadratic polynomial map $\Phi\colon N\to N$, and the idempotents of weight one are its fixed points.

Now \eqref{eq:PLT} says that the iterates of $\Phi$ are linearly dependent: some nonzero polynomial $p$ satisfies $p(\Phi)=\sum_kp_k\Phi^k=0$. This means that $\Phi$ is a \emph{locally finite} polynomial endomorphism in the sense of Furter and Maubach \cite{FM07}. Precisely (Proposition~\ref{prop:LF}): \emph{$A$ is plenary train if and only if $\Phi$ is locally finite, if and only if the degrees of the iterates $\Phi^k$ are bounded, and then $C_A=\operatorname{lcm}(T-1,p_\Phi)$}, where $p_\Phi$ is the minimal vanishing polynomial of $\Phi$.

The two parts of the paper use this dictionary in two different ways. To disprove Conjecture~1, it suffices to show that the sequence $(\deg\Phi^k)_{k\geq 1}$ is unbounded (Theorem~\ref{thm:A5eps}). This is a short computation with coordinates. To study Conjecture~2, we use the structure theory of locally finite maps. At an idempotent $e$ one has $\Phi(0)=0$, and the linear part of $\Phi$ is $2L_e|_N$. The eigenvalues of the linear part of a locally finite map govern the roots of its minimal vanishing polynomial (Theorem~\ref{thm:eigen}, a special case of \cite[Theorem~1.2]{FM07}). This is also the content of the ``linearisation of the squaring operator'' discussed by Holgate \cite{Hol89}. Theorem~\ref{thm:B} is obtained by linearising $\Phi$ at an idempotent.

\medskip
\noindent\textbf{Other results.} Besides Theorems A, B, C and D, the paper contains the following additional results.

\smallskip
\noindent\emph{Around Conjecture 1.} A nilpotent weight-zero ideal forces the plenary property under further conditions, for instance if $N^2=0$, or if $A$ is a train algebra in the sense of Lyubich with $N^2$ one-dimensional and annihilated by $N$. It does not do so in general (Proposition~\ref{prop:nilp} and the remark following it). We also give a six-dimensional family of train algebras in the sense of Lyubich, with a monogenic member, which are not plenary train and whose weight-zero ideal is not nilpotent (Theorem~\ref{thm:main7}). This holds in characteristic $0$ and, for the member $B_6'$, in every characteristic $\ne2$.

\medskip
\noindent\emph{Train algebras in the sense of Lyubich.} 
A baric algebra is called \emph{train in the sense of Lyubich} if, for all elements $x$ of the same weight, the multiplication operators $L_x$ have the same characteristic polynomial (see Section~\ref{sec:prelim}). We consider the hierarchy of train and genetic properties~\cite{PZ1}:

\smallskip
\begin{center}
special train $\Rightarrow$ genetic $\Rightarrow$ train in the sense of Lyubich $\Rightarrow$ principal train.
\end{center}

\smallskip
\noindent The last implication is not known to be reversible (Question~\ref{q:ltrain} below). A train algebra in the sense of Lyubich has an Engel weight-zero ideal (all $L_u$, $u\in N$, are nilpotent), and its trace form $\tr(L_xL_u)$ vanishes for $u\in N$. We prove the following. Let $A$ be a principal train algebra with Engel weight-zero ideal, and let $e$ be an idempotent of weight one such that $L_e|_N$ is diagonalisable. Suppose that its eigenvalues different from $\tfrac12$ are simple roots of $Q$. Then the trace form vanishes (Theorem~\ref{thm:trace}). We also analyse the case of rank $4$ (Theorem~\ref{thm:rank4}). For Guzzo's embedding algebras $[N,h_r]$, the Lyubich property is equivalent to the Engel property of the right-nilalgebra $N$ (Proposition~\ref{prop:guzzo}). Hence an affirmative answer to the question whether every principal train algebra is a train algebra in the sense of Lyubich would imply that every finite-dimensional commutative right-nilalgebra is Engel (Corollary~\ref{cor:engel}). Recall that the Engel property is known to hold for commutative right-nilalgebras of nilindex $4$ in characteristic $\neq 2, 3$ \cite{GF08}.
\medskip

The paper is organised as follows. Section~\ref{sec:prelim} fixes the notation and states the homogeneous forms of the train identities. Section~\ref{sec:tools} contains the technical tools: eigenvalues of $L_e|_N$ at an idempotent, linear recurrences, and the squaring map $\Phi$ with local finiteness. Section~\ref{sec:nonplenary} treats Conjecture~1, while Sections~\ref{sec:linear} and~\ref{sec:example} address Conjecture~2. Section~\ref{sec:existence} is devoted to the existence of idempotents. Section~\ref{sec:lyubich} focuses on the trace form; it uses only Section~\ref{sec:tools} and the notation of Section~\ref{sec:prelim}. Finally, the last section collects some open questions.

\section{Preliminaries}
\label{sec:prelim}

We keep the notation of the Introduction: $(A,\omega)$ is a baric algebra, $N=\ker\omega$, $\Ho=\omega^{-1}(1)$, and (T), (PLT) are the identities displayed there.

\medskip\noindent\emph{Homogeneous forms.} Both (T) and (PLT) are stated on $\Ho$, which makes them parallel. Since $\K$ is infinite, they are equivalent to identities on the whole of $A$. They read
\begin{align}
&x^m+\gamma_1\,\omega(x)\,x^{m-1}+\gamma_2\,\omega(x)^{2}\,x^{m-2}+\dots+\gamma_{m-1}\,\omega(x)^{m-1}\,x=0, \label{eq:Thom}\\
&x^{[m+1]}+c_1\,\omega(x)^{n_1}\,x^{[m]}+c_2\,\omega(x)^{n_2}\,x^{[m-1]}+\dots+c_m\,\omega(x)^{n_m}\,x=0, \label{eq:PLThom}
\end{align}
for all $x\in A$, where $n_i=2^{m-i}(2^i-1)$ for $i\in\{1,\dots,m\}$, that is, $n_1=2^{m-1}$, $n_2=3\cdot2^{m-2}$, $\dots$, $n_m=2^m-1$. Indeed, $x^k$ and $x^{[k]}$ are homogeneous of degrees $k$ and $2^{k-1}$ in $x$. Hence \eqref{eq:Thom} and \eqref{eq:PLThom} follow from (T) and (PLT) by scaling on the set $\{\omega\ne0\}$. They hold on all of $A$, because this set is Zariski dense in $A$ and $\K$ is infinite \cite[Lemma~3.7(ii)]{PZ1}.

For the definitions of genetic and special train algebras we refer to \cite{Lyu92, WB80, PZ1}. Recall from the Introduction the definition of \cite{Lyu92,PZ1}: a baric algebra is a train algebra in the sense of Lyubich if the characteristic polynomial of $L_z$ depends only on $\omega(z)$, where $L_z\colon y\mapsto zy$ is the left multiplication by $z$. By homogeneity, this holds if and only if $\det(\lambda-M_x)$ is independent of $x\in\Ho$, where $M_x=L_x|_N$ \cite[Remark~3.10]{PZ1}. Every train algebra in the sense of Lyubich is a principal train algebra \cite{Lyu92}, \cite[\S2]{PZ1}. An algebra $N$ is \emph{Engel} if $L_u$ is nilpotent for every $u\in N$, and \emph{right-nil} (of index $s$) if $u^s=0$ for all $u\in N$. The \emph{right powers} of $N$ are $N^{\langle1\rangle}=N$ and $N^{\langle k+1\rangle}=N^{\langle k\rangle}N$. For commutative algebras, $N$ is nilpotent in the usual sense (all products of $r$ elements vanish, whatever the bracketing) if and only if $N^{\langle k\rangle}=0$ for some $k$, although the two indices $r$ and $k$ may differ \cite[Proposition~1, p.~82]{ZSSS82}. In a principal train algebra $(A, \omega)$, the weight-zero ideal $N=\ker\omega$ is right-nil, since \eqref{eq:Thom} reads $u^m=0$ on $N$.

\section{Technical tools}\label{sec:tools}

\subsection{Baric algebras and train identities}
Throughout this section, $(A,\omega)$ is a baric algebra, $N=\ker\omega$, $n=\dim N$, and $\Ho=\omega^{-1}(1)$. For $x\in A$ let $L_x\colon A\to A$, $y\mapsto xy$. We fix $e\in\Ho$ and put, as in \cite{PZ1},
\[
E=L_e|_N,\quad \Lambda_u=L_u|_N\ (u\in N),\quad M_x=L_x|_N=E+\Lambda_u\ \ (x=e+u\in\Ho),\quad d(x)=x^2-x .
\]
Note that $d(x)\in N$ for $x\in\Ho$, and that $d(e+u)=d_0+(2E-1)u+u^2$ with $d_0=e^2-e$. An \emph{idempotent of weight one} is an $e\in\Ho$ with $e^2=e$; if $e$ is one, $d(e+u)=(2E-1)u+u^2$.

\medskip We shall use the following fact from \cite[\S3]{PZ1} and present a proof for completeness.

\begin{lemma}[train relation]\label{lem:train}
(a) If $A$ is a principal train algebra with principal train polynomial $X(X-1)Q(X)$, then for $x\in\Ho$ and $k\ge1$ one has $x^{k+1}-x^k=M_x^{k-1}d(x)$ and $Q(M_x)d(x)=0$.\\
(b) Conversely, if $Q\in\K[X]$ is monic and $Q(M_x)d(x)=0$ for all $x\in\Ho$, then $A$ satisfies \eqref{eq:T} with the polynomial $X(X-1)Q(X)$.\\
(c) The set $I=\{Q\in\K[X]:Q(M_x)d(x)=0\ \forall x\in\Ho\}$ is an ideal of $\K[X]$, and $I\ne0$ if and only if $A$ is a principal train algebra. In that case, its monic generator $Q_0$ is the polynomial $Q$ of least degree in (T), and the \emph{rank} (least $m$ in \eqref{eq:T}) is $\deg Q_0+2$.
\end{lemma}

\begin{proof} For $x\in \Ho$ we have
$x^2-x=d(x)$, and if $x^{k}-x^{k-1}=M_x^{k-2}d(x)\in N$ then $x^{k+1}-x^k=L_x(x^k-x^{k-1})=M_x^{k-1}d(x)$. Summing, $x^{r}=x+\sum_{i=1}^{r-1}M_x^{i-1}d(x)$; substituting into \eqref{eq:T} for $x\in\Ho$ and using $P(1)=0$ gives $Q(M_x)d(x)=0$ (the explicit computation is in \cite[Lemma~3.4]{PZ1}). The converse and the statements about $I$ are \cite[Lemma~3.7]{PZ1}; the converse uses that the polynomial map $F(x)=\sum_kf_k\omega(x)^{m-k}x^k$ is homogeneous and vanishes on $\{\omega\ne0\}$ by scaling, hence on $A$ since $\K$ is infinite.
\end{proof}

From Lemma~\ref{lem:train}, we deduce the following.

\begin{lemma}\label{lem:eigen}
   Let $A$ be a principal train algebra with principal train polynomial $X(X-1)Q(X)$ and let $e$ be an idempotent of weight one. Then $(2E-1)Q(E)=0$ on $N$, where $E=L_e|_N$. In particular, every eigenvalue of $E$ is $\frac 12$ or a root of $Q$.
\end{lemma}

\begin{proof}
For $u\in N$ put $x=e+u\in H$. Then $M_x=E+\Lambda_u$ and, since $e^2=e$, $d(x)=(2E-1)u+u^2$. According to Lemma~\ref{lem:train}, $Q(M_x)\,d(x)=0$ for all $u\in N$. Now, $Q(M_x)\,d(x)$ is a polynomial map in $u$, whose homogeneous component of degree one is $(2E-1)Q(E)u$. Since $\K$ is infinite, every homogeneous component of a vanishing polynomial map vanishes. Hence $(2E-1)Q(E)u=0$ for all $u\in N$, as required.
\end{proof}

\subsection{Linear recurrences}
Let $V$ be a finite-dimensional vector space over $\Kb$ and let $\mathcal S(V)=V^{\N}$ be the space of sequences $s=(s_k)_{k\ge0}$, with the shift $\E$. For a polynomial $C\in\Kb[T]$ put $\ker C(\E)=\{s:C(\E)s=0\}$. We shall apply this with $V=A\otimes\Kb$ and $s_k=x^{[k+1]}$ ($k\ge0$).

\begin{lemma}\label{lem:seq}
Assume $\operatorname{char}\K=0$ and let $C=\prod_{\lambda}(T-\lambda)^{m_\lambda}$ be monic.
\begin{enumerate}[label=(\roman*)]
\item We have $\ker C(\E)=\bigoplus_\lambda\ker(\E-\lambda)^{m_\lambda}$; for $\lambda\ne0$, $\ker(\E-\lambda)^m$ consists of the sequences $k\mapsto q(k)\lambda^k$ with $q\in V[k]$ of degree $<m$, and $\ker\E^m$ consists of the sequences vanishing for $k\ge m$. We write $s=\sum_\lambda s^{(\lambda)}$ and call $s^{(\lambda)} \in \ker(\E-\lambda)^{m_\lambda}$ the \emph{component of base $\lambda$} of $s\in\ker C(\E)$.
\item The shift and every linear map $V\to V'$ applied termwise preserve components: $(\E s)^{(\lambda)}=\E(s^{(\lambda)})$, $(fs)^{(\lambda)}=f(s^{(\lambda)})$.
\item If $V=A$ is an algebra, $s\in\ker C(\E)$ and $t\in\ker C'(\E)$, then the product sequence $st=(s_kt_k)$ lies in $\ker C''(\E)$ for a suitable monic $C''$ whose roots are the products $\lambda\mu$ of roots of $C$ and $C'$, and for every $\nu$
\[
(st)^{(\nu)}=\sum_{\lambda\mu=\nu}s^{(\lambda)}t^{(\mu)} .
\]
\end{enumerate}
\end{lemma}

\begin{proof}
(i) $\ker C(\E)$ is finite-dimensional (a sequence in it is determined by $s_0,\dots,s_{\deg C-1}$) and $\E$-stable, and the minimal polynomial of $\E$ on it divides $C$; the primary decomposition gives the direct sum. For $\lambda\ne0$ the sequences $q(k)\lambda^k$ with $\deg q<m$ lie in $\ker(\E-\lambda)^m$, since $(\E-\lambda)\bigl(q(k)\lambda^k\bigr)=\lambda\,(q(k+1)-q(k))\,\lambda^k$ and $q(k+1)-q(k)$ has degree $<\deg q$. They form a subspace of dimension $m\dim V$ (the functions $k\mapsto k^j$, $j<m$, are linearly independent on $\N$ since $\operatorname{char}\K=0$), which is the dimension of $\ker(\E-\lambda)^m$; the case $\lambda=0$ is clear. (ii) follows from the description in (i). (iii) We have  $(q(k)\lambda^k)(r(k)\mu^k)=(qr)(k)(\lambda\mu)^k$, and the product of a sequence with a sequence vanishing for $k\ge m$ vanishes for $k\ge m$; so $st$ is a sum of sequences of bases $\lambda\mu$, which lies in $\ker C''(\E)$ for $C''=\prod_{\lambda,\mu}(T-\lambda\mu)^{m_\lambda+m'_\mu}$, and the formula for the components follows from the uniqueness of the decomposition in (i).
\end{proof}

\begin{lemma}\label{lem:mult}
Let $p\in\Kb[T]$ and $s\in\ker p(\E)$. Then the sequence $(ks_k)_{k\ge0}$ lies in $\ker p(\E)^2$.
\end{lemma}

\begin{proof}
Let $M$ be the operator $(s_k)\mapsto(ks_k)$. Then $\E M-M\E=\E$, hence $\E^jM-M\E^j=j\E^j$ and $p(\E)M=Mp(\E)+\E p'(\E)$. Therefore $p(\E)(Ms)=\E p'(\E)s$ and $p(\E)^2(Ms)=\E p'(\E)p(\E)s=0$.
\end{proof}

\subsection{The squaring map and local finiteness}
Let $(A,\omega)$ be a baric algebra and $e\in\Ho$. Define the polynomial map
\begin{equation}\label{eq:Phi}
\Phi\colon N\to N,\qquad \Phi(u)=d_0+2Eu+u^2\qquad(d_0=e^2-e),
\end{equation}
so that $(e+u)^2=e+\Phi(u)$ and $x^{[k+1]}=e+\Phi^k(u)$ for $x=e+u\in\Ho$. The degree of a polynomial map $F\colon N\to N$ is the maximum of the degrees of its coordinate functions. Following \cite{FM07}, a polynomial map $F\colon N\to N$ is \emph{locally finite} if there is a nonzero $p=\sum_kp_kT^k\in\K[T]$ with $p(F):=\sum_kp_kF^k=0$ (sum of maps, $F^0=\mathrm{id}$); such $p$ is a \emph{vanishing polynomial}. The vanishing polynomials form an ideal $I_F$ of $\K[T]$: indeed $(Tp)(F)=p(F)\circ F$. Its monic generator is the minimal vanishing polynomial $p_F$. The set
\[
I_A=\{C\in\K[T]:\ C(\E)(x^{[k]})_{k\ge1}=0\ \text{for all }x\in\Ho\}
\]
is also an ideal of $\K[T]$, and $A$ is a plenary train algebra if and only if $I_A\ne0$; its monic generator is the \emph{plenary train polynomial} $C_A$, and its roots are the \emph{plenary train roots}. Applying $\omega$ to \eqref{eq:PLT} shows $C(1)=0$ for every $C\in I_A$.

\begin{proposition}\label{prop:LF}
Let $(A,\omega)$ be a baric algebra and $e\in\Ho$.
\begin{enumerate}[label=(\roman*)]
\item $I_A=(T-1)\K[T]\cap I_\Phi$; hence $A$ is a plenary train algebra if and only if $\Phi$ is locally finite, and then $C_A=\lcm(T-1,p_\Phi)$.
\item $\Phi$ is locally finite if and only if $\sup_k\deg\Phi^k<\infty$.
\end{enumerate}
\end{proposition}

\begin{proof}
(i) We first prove that $I_A=(T-1)\K[T]\cap I_\Phi$. Let $C=\sum_j a_j T^j$ and $x=e+u\in\Ho$. For every $k\ge1$,
\[
\sum_ja_jx^{[j+k]}=C(1)\,e+\sum_j a_j\Phi^j\bigl(\Phi^{k-1}(u)\bigr).
\]
Since $A=\K e\oplus N$, this sum is zero if and only if its $e$-component and its $N$-component are both zero. As $u\in N$ is arbitrary, the case $k=1$ implies all the others: replace $u$ by $\Phi^{k-1}(u)$. Hence $C\in I_A$ if and only if $C(1)=0$ and $C\in I_\Phi$. This proves the equality. If $\Phi$ is not locally finite, then $I_\Phi=0$, so $I_A=0$ and $A$ is not plenary train. Conversely, if $\Phi$ is locally finite, then $I_\Phi=(p_\Phi)$ with $p_\Phi\ne0$, so $I_A=(T-1)\mathbb K[T]\cap(p_\Phi)$ is generated by $\operatorname{lcm}(T-1,p_\Phi)\ne0$. Hence $A$ is plenary train and $C_A=\operatorname{lcm}(T-1,p_\Phi)$. \\
(ii) If $p(\Phi)=0$ with $p$ monic of degree $m$, then $\Phi^k$ is a linear combination of $\Phi^0,\dots,\Phi^{m-1}$ for every $k$, so the degrees are bounded by $\max_{j<m}\deg\Phi^j$. Conversely, if $\deg\Phi^k\le d$ for all $k$, the iterates lie in the finite-dimensional space of polynomial maps of degree $\le d$ and are linearly dependent.
\end{proof}

Over $\mathbb C$, Proposition~\ref{prop:LF}(ii) is part of \cite[Theorem~1.1]{FM07}, which adds the equivalence with the local finiteness of the linear operator $\Phi^\#\colon f\mapsto f\circ\Phi$ on the polynomial ring $\K[N]$ of polynomial functions on $N$. This property is the precise form of Holgate's ``linearisation of the squaring operator'' \cite{Hol89}. Indeed, \eqref{eq:PLT} holds if and only if the coordinate functions lie in a finite-dimensional $\Phi^\#$-stable space $W$. In that case $\Phi$ is the restriction of the linear map $(\Phi^\#|_W)^{\mathsf T}$ to the image of the polynomial embedding $u\mapsto(w(u))_{w\in W}$.

\section{Principal train algebras which are not plenary train}\label{sec:nonplenary}

\subsection{Known results and Holgate's assertion}
    In the literature on baric algebras arising from genetic models, several classes of principal train algebras are known to be plenary train (see \cite[\S4.C]{WB80}). Etherington \cite{Eth40} showed that every principal train algebra of rank $2$ or $3$ is plenary train. Guti\'errez Fern\'andez \cite[Th.~4]{GF00} proved that every genetic algebra is plenary train, extending the particular case of genetic algebras possessing an idempotent, due to Heuch \cite{Heu72} and Holgate \cite{Hol67}; see \cite[Th.~4.21]{WB80}. In addition, Guti\'errez Fern\'andez asked in \cite[Problem~1]{GF00} whether every principal train algebra is plenary train.

Holgate \cite[Th.~3]{Hol84} asserted that every finite-dimensional principal train algebra is plenary train, that is, satisfies \eqref{eq:PLT}. His proof combines the incorrect corollary of \cite{Hol84} discussed in \cite[Section~6]{PZ1} with the classical fact that genetic algebras satisfy \eqref{eq:PLT}. The proof is therefore invalid, and the statement itself is false: by Theorem~\ref{thm:A5eps}, it already fails in dimension $5$, even for monogenic train algebras in the sense of Lyubich whose weight-zero ideal is nilpotent. In \S\ref{ssec:nilp} we give conditions under which a nilpotent weight-zero ideal does force the plenary property, and in \S\ref{ssec:B6} a six-dimensional family with non-nilpotent weight-zero ideal.

\medskip
Throughout this section $\K$ is an infinite field of characteristic $\ne2$, and we use the notation of \S\ref{sec:prelim} and \S\ref{sec:tools}. Here, the notations $\Phi$, $d_0=e^2-e$ and $E=L_e|_N$ refer to a fixed element $e\in\Ho$. By Proposition~\ref{prop:LF}(i),(ii), \emph{$A$ is plenary train if and only if $\sup_k\deg\Phi^k<\infty$}; this is the criterion used below.

\subsection{The family \texorpdfstring{$A_5(\varepsilon)$}{A5(eps)}}
We recall from \cite[Theorem~5.4]{PZ1} the algebras $A_5(\varepsilon)$, $\varepsilon\in\K$, with basis $e,n,p,q,r$, weight function given by $\omega(e)=1$, $\omega(n)=\omega(p)=\omega(q)=\omega(r)=0$, and nonzero products
\begin{equation}\label{eq:A5eps}
e^2=e+n,\quad en=\varepsilon n+p,\quad ep=q,\quad eq=r,\quad nq=p,\quad nr=-q .
\end{equation}
Each $A_5(\varepsilon)$ is monogenic, generated by $e$. It has a nilpotent weight-zero ideal and is not genetic. It is also a train algebra in the sense of Lyubich, with $\chi_{L_x}(\lambda)=(\lambda-\omega(x))(\lambda-\varepsilon\omega(x))\lambda^3$. Its principal train polynomial is $X^4(X-1)(X-\varepsilon)$, of rank $6$. The algebras $A_5(\varepsilon)$ are pairwise non-isomorphic, and we put $A_5:=A_5(0)$. Their plenary behaviour depends on $\varepsilon$, as the following result shows.

\begin{theorem}\label{thm:A5eps}
Let $\varepsilon\in\K$ and $\rho=2\varepsilon$. Then $A_5(\varepsilon)$ is a plenary train algebra if and only if $\rho\in\{0,1\}$.
\end{theorem}

\begin{proof}
For $y=e+an+bp+cq+dr\in\Ho$ one has, from \eqref{eq:A5eps} (note $e\cdot(an+bp+cq+dr)=a(\varepsilon n+p)+bq+cr$ and $(an+bp+cq+dr)^2=2ac\,p-2ad\,q$),
\begin{equation}\label{eq:sq5}
y^2=e+(1+\rho a)\,n+2a(1+c)\,p+2(b-ad)\,q+2c\,r .
\end{equation}

\smallskip
\noindent\emph{Case $\rho\notin\{0,1\}$.} Let $x=e+s\,n\in\Ho$ with $s\in\K$, and write $x^{[k+1]}=e+a_kn+b_kp+c_kq+d_kr$. By \eqref{eq:sq5},
\[
\begin{gathered}a_0=s,\ b_0=c_0=d_0=0,\\ a_{k+1}=1+\rho a_k,\ b_{k+1}=2a_k(1+c_k),\ c_{k+1}=2(b_k-a_kd_k),\ d_{k+1}=2c_k .\end{gathered}
\]
We regard $s$ as an indeterminate; all $a_k,\dots,d_k$ are then polynomials in $s$, and since $\K$ is infinite they are determined by their values. Clearly $a_k=\rho^ks+(1+\rho+\dots+\rho^{k-1})$, so $\deg a_k=1$, and
\[
a_{k-1}-a_k=\rho^{k-1}\bigl((1-\rho)s-1\bigr).
\]
Substituting $b_k=2a_{k-1}(1+c_{k-1})$ and $d_k=2c_{k-1}$ (valid for $k\ge1$) gives
\begin{equation}\label{eq:ck}
c_{k+1}=4\Bigl[\,a_{k-1}+\rho^{k-1}\bigl((1-\rho)s-1\bigr)\,c_{k-1}\Bigr]\qquad(k\ge1).
\end{equation}
We have $c_1=0$, $c_2=4s$ and $c_3=4a_1=4(1+\rho s)$; thus $c_2$ and $c_3$ have degree $1$, since $\rho\ne0$. If $\deg c_{k-1}\ge1$, then the second term of \eqref{eq:ck} has degree $1+\deg c_{k-1}\ge2>\deg a_{k-1}$, because $\rho\ne0,1$ and $\operatorname{char}\K\ne2$. Hence $\deg c_{k+1}=1+\deg c_{k-1}$ for all $k\ge3$, and $\deg c_k\to\infty$.

Suppose that $A_5(\varepsilon)$ satisfies \eqref{eq:PLT} with $C=\sum_{i\le m}\beta_iT^i$. Then the $q$-coordinate gives $c_{k+m}=-\sum_{i<m}\beta_ic_{k+i}$ as an identity in $\K[s]$ for all $k\ge0$. Hence $\deg c_k\le\max(\deg c_0,\dots,\deg c_{m-1})$ for all $k$. This contradicts $\deg c_k\to\infty$.

\smallskip
\noindent\emph{Case $\rho=0$.} This is the algebra $A_5$ of Example~\ref{ex:A5}, which is plenary train (see Remark~\ref{rem:A5A6} for the computation, valid in every characteristic $\ne2$).

\smallskip
\noindent\emph{Case $\rho=1$.} Let $y=e+an+bp+cq+dr\in\Ho$ with $a,b,c,d$ indeterminates, and write $y^{[k]}=e+a_kn+b_kp+c_kq+d_kr$ (so $a_1=a,\dots$). By \eqref{eq:sq5} with $\rho=1$,
\[
a_{k+1}=a_k+1,\quad b_{k+1}=2a_k(1+c_k),\quad c_{k+1}=2(b_k-a_kd_k),\quad d_{k+1}=2c_k .
\]
Put $u_k=b_k-a_kd_k$. Then $c_{k+1}=2u_k$ and
\[
u_{k+1}=2a_k(1+c_k)-(a_k+1)\,2c_k=2a_k-2c_k,
\]
so $c_{k+2}=4a_k-4c_k$. Since $a_k=a+k-1$ has degree $1$ and $c_1=c$, $c_2=2(b-ad)$ have degree $\le2$, induction gives $\deg c_k\le2$ for all $k$; hence $\deg d_k\le2$ and $\deg b_k\le3$ for all $k$. The degrees of the plenary powers of the generic element $y$ are bounded, i.e.\ $\sup_k\deg\Phi^k<\infty$, and $A_5(\tfrac12)$ is plenary train by Proposition~\ref{prop:LF}(ii).
\end{proof}

Theorem~\ref{thm:A5eps} provides counterexamples to Conjecture~1 in dimension $5$. Conversely, there are none in smaller dimension.

\begin{proposition}\label{prop:dim4}
Every principal train algebra of dimension at most $4$ is plenary train.
\end{proposition}

\begin{proof}
By \cite[Theorem~A]{PZ1}, such an algebra is genetic, hence plenary train by \cite[Th.~4]{GF00}.
\end{proof}

Together, these two results determine the smallest dimension in which Conjecture~1 fails.

\begin{corollary}[optimal dimension]\label{cor:optdim}
The least dimension of a principal train algebra which is not plenary train is $5$. The bound is attained by $A_5(1)$, a monogenic train algebra in the sense of Lyubich with nilpotent weight-zero ideal. Thus, Conjecture~1 fails already in dimension $5$, and a nilpotent weight-zero ideal does not imply the plenary train property.
\end{corollary}

\begin{proof}
By Proposition~\ref{prop:dim4}, every principal train algebra of dimension $\le4$ is plenary train. For dimension $5$ take $A_5(1)$ in Theorem~\ref{thm:A5eps} ($\rho=2\notin\{0,1\}$ as $\operatorname{char}\K\ne2$). By the properties of $A_5(\varepsilon)$ recalled before Theorem~\ref{thm:A5eps}, $A_5(1)$ is monogenic and a train algebra in the sense of Lyubich. Moreover, its weight-zero ideal $N=\spn\{n,p,q,r\}$ is nilpotent: by \eqref{eq:A5eps}, $N^{\langle2\rangle}=\spn\{p,q\}$, $N^{\langle3\rangle}=\K p$ and $N^{\langle4\rangle}=pN=0$.
\end{proof}

\begin{remark}[$A_5$ and $A_6$ are plenary train]\label{rem:A5A6}
The algebras $A_5$ and $A_6$ of \cite{PZ1} do not contradict \cite[Th.~3]{Hol84}. Note that $A_5=A_5(0)$ is a member of the family $A_5(\varepsilon)$ of \cite[Theorem~5.4]{PZ1}, and that a deformation of $A_5$ inside this family does contradict it (Theorem~\ref{thm:A5eps}). In $A_5$, for $y=e+an+bp+cq+dr\in\Ho$,
\[
y^2=e+n+2a(1+c)\,p+2(b-ad)\,q+2c\,r .
\]
In particular, $x^{[2]}$ has $a=1$ for every $x\in\Ho$. From $x^{[2]}$ on, squaring acts on $(b,c,d)$ by the affine map $(b,c,d)\mapsto(2+2c,\,2b-2d,\,2c)$, with fixed point $(10,4,8)$ and a linear part with zero cube. Hence $x^{[5]}=e+n+10p+4q+8r$, an idempotent, for every $x\in\Ho$, and $x^{[6]}=x^{[5]}$.

The situation is similar in $A_6$, the algebra of \cite[Theorem~5.3]{PZ1}. It has a basis $e,s,t,p,q,r$ with $e^2=e+s+p$, $es=t$, $sq=p$, $sr=-q$, $tp=q$, $tq=r$, all other products of basis vectors being zero. Its weight-zero ideal is thus Suttles's algebra, the classical five-dimensional non-nilpotent, solvable, power-associative nilalgebra \cite{Sut72}. This is not the family $B_6^{(\tau)}$ of \S\ref{ssec:B6}. For $y=e+\alpha s+\beta t+\gamma p+\delta q+\zeta r\in\Ho$,
\[
y^2=e+s+2\alpha t+(1+2\alpha\delta)p+2(\beta\gamma-\alpha\zeta)q+2\beta\delta\,r.
\]
Consequently, for every $x\in\Ho$, $x^{[2]}$ has $\alpha=1$, and $x^{[3]}=(x^{[2]})^2$ has $\alpha=1$ and $\beta=2$. From $x^{[3]}$ on, squaring acts on $(\gamma,\delta,\zeta)$ by the affine map $(\gamma,\delta,\zeta)\mapsto(1+2\delta,\,4\gamma-2\zeta,\,4\delta)$. It has the fixed point $(9,4,16)$ and a linear part with zero cube, so three more squarings reach the fixed point. Hence $x^{[6]}=e+s+2t+9p+4q+16r$, an idempotent, and $x^{[7]}=x^{[6]}$ for every $x\in\Ho$. In both algebras, every population thus reaches, after finitely many generations, the same stationary state.
\end{remark}

\begin{remark}\label{rem:origin}
(a) The failure in $A_5(\varepsilon)$ has a transparent origin. The quotient $A_5(\varepsilon)/W$, with $W=\spn\{p,q,r\}$, is the genetic algebra $\langle e,n\rangle$ with train root $\varepsilon$. Hence the $n$-coordinate $a_k$ of the plenary powers is non-constant: $a_k=\rho^ks+\dots$ for $\rho=2\varepsilon\ne0$. The action of $x$ on $W$ is given by the nilpotent matrix $M(a,1)$ of the proof of \cite[Prop.~5.2]{PZ1}, for every $a$. However, a product of such matrices with \emph{different} parameters $a_k$ does not vanish. So the degree in $s$ of the coordinates in $W$ keeps growing. For $\varepsilon=0$, the coordinate $a_k=1$ is constant for $k\ge1$. The products then stabilise, and $A_5$ is plenary.

(b) For $\varepsilon=\frac12$ the plenary powers have no stationary state, since $a_k$ increases by $1$ at each step, but the degrees stay bounded because of the cancellation in $u_{k+1}$ above. Theorem~\ref{thm:A5eps} thus shows that the plenary property is lost by moving the parameter $\varepsilon$ inside a family of non-genetic algebras.
\end{remark}

\subsection{The plenary condition when the weight-zero ideal is nilpotent}\label{ssec:nilp}
The family $A_5(\varepsilon)$ shows that a nilpotent weight-zero ideal does not suffice. Here are situations in which it does.

\begin{proposition}\label{prop:nilp}
Let $(A,\omega)$ be a commutative baric algebra over an infinite field $\K$ of characteristic $\ne2$.
\begin{enumerate}[label=(\alph*)]
\item If $N^2=0$, then $A$ is plenary train.
\item  Let $S_E=\K[E]\,N^2\subseteq N$ be the smallest $E$-invariant subspace
containing $N^2$.\\ If $S_E\subseteq\Ann(N)=\{w\in N: wN=0\}$ (this forces $N^2N=0$), then $A$ is plenary train.
\item If $A$ is a train algebra in the sense of Lyubich with $N^2=\K z_0$ and $z_0N=0$ (type (ii) of \cite[Lemma~3.8]{PZ1}), then $A$ is plenary train.
\end{enumerate}
\end{proposition}

\begin{proof}
(a) Here $\Phi(u)=d_0+2Eu$ is affine, so every $\Phi^k$ has degree $\le1$; apply Proposition~\ref{prop:LF}(ii).

(b) Let $\pi\colon N\to N/S_E$ be the quotient map. Since $S_E$ is $E$-invariant and $u^2\in N^2\subseteq S_E$, we have $\pi\Phi(u)=\bar d_0+2\bar E\,\pi(u)$, an affine map in $\pi(u)$; hence $\pi\Phi^k(u)$ has degree $\le1$ in $u$ for every $k$. Next, $(u+w)^2=u^2$ for $w\in\Ann(N)$, since $uw=0=w^2$; as $S_E\subseteq\Ann(N)$, there is a quadratic map $\rho\colon N/S_E\to N^2$ with $u^2=\rho(\pi(u))$. Therefore $\Phi^{k+1}(u)=d_0+2E\,\Phi^k(u)+\rho\bigl(\pi\Phi^k(u)\bigr)$, and by induction $\deg\Phi^k\le2$ for all $k$ (since $N^2\subseteq S_E$, $\pi\Phi^k(u)$ has degree $\le1$, so the forcing term has degree $\le2$). Apply Proposition~\ref{prop:LF}(ii).

(c) Write $uv=\varphi(u,v)z_0$ and take $x=e+\tau u\in\Ho$. By \cite[Remark~3.10]{PZ1}, $\det(\lambda-E-\tau\Lambda_u)=\det(\lambda-E)$, and \cite[Lemma~3.11]{PZ1} gives $\tr(E^j\Lambda_u)=0$ for all $j,u$. As in the proof of \cite[Lemma~3.12]{PZ1} (type (ii)), $\tr(E^j\Lambda_u)=\varphi(u,E^jz_0)$, so $E^jz_0\in\operatorname{rad}\varphi=\Ann(N)$ for all $j$. Thus $S_E=\K[E]z_0\subseteq\Ann(N)$, and (b) applies.
\end{proof}

\begin{remark}
Proposition~\ref{prop:nilp} does not extend to all nilpotent $N$: in $A_5(1)$ one has $N^2N=\K p\ne0$, and $S_E=\K[E]N^2\ni q,r$ is not contained in $\Ann(N)=\K p$; the algebra is not plenary (Theorem~\ref{thm:A5eps}).
\end{remark}

\subsection{Six-dimensional examples with non-nilpotent weight-zero ideal}\label{ssec:B6}
The family $A_5(\varepsilon)$ has a nilpotent weight-zero ideal. The following six-dimensional family $B_6^{(\tau)}$ shows that the plenary train condition also fails when the weight-zero ideal is \emph{not} nilpotent, in every characteristic $\ne2$ for $\tau=0$ and in characteristic $0$ for all $\tau$; it contains a monogenic example ($\tau=1$). Let $\mathfrak S$ be the five-dimensional commutative algebra with basis $y,v,p,q,r$ and nonzero products
\begin{equation}\label{eq:Sut}
yy=v,\quad yv=p,\quad yq=p,\quad yr=-q,\quad vp=q,\quad vq=r .
\end{equation}
It is a modification of Suttles's algebra \cite[(3)]{PZ1}: the basis vectors $s,t$ are renamed $y,v$, and the two products $yy=v$ and $yv=p$ are added; in particular $\mathfrak S$ is generated by $y$. (It is not Holgate's algebra $B$ of \cite[\S5.7]{PZ1}). For $\tau\in\K$ let $B_6^{(\tau)}=\K e\oplus \mathfrak S$ be the baric extension of \cite[Prop.~3.3]{PZ1} with $u=\tau y$ and $D=\tfrac12 \mathrm{id}_{\mathfrak S}$:
\begin{equation}\label{eq:B6tau}
e^2=e+\tau y,\qquad eb=\tfrac12 b\quad(b\in \mathfrak S),
\end{equation}
and put $B_6'=B_6^{(0)}$, $B_6''=B_6^{(1)}$. For $\tau=0$ this is Guzzo's embedding \cite{Guz94} of the right-nilalgebra $\mathfrak S$, that is, Abraham's idempotent construction applied to $\mathfrak S$ instead of Suttles's algebra.

\begin{lemma}\label{lem:A6}
Let $\tau\in\K$, $W=\spn\{p,q,r\}$ and $u=\alpha y+\beta v+\gamma p+\delta q+\varphi r\in \mathfrak S$.
\begin{enumerate}[label=(\roman*)]
\item $L_u$ maps $\mathfrak S$ into $\K v\oplus W$ and $\K v\oplus W$ into $W$, and $L_u|_W=M(\alpha,\beta)$ in the basis $(p,q,r)$, in the notation of the proof of \cite[Prop.~5.2]{PZ1}; hence $(L_u|_{\mathfrak S})^5=0$. Moreover
\[
u^2=\alpha^2v+2\alpha(\beta+\delta)\,p+2(\beta\gamma-\alpha\varphi)\,q+2\beta\delta\, r .
\]
\item $\chi_{L_x}(\lambda)=(\lambda-\omega(x))\bigl(\lambda-\tfrac12\omega(x)\bigr)^5$ for every $x\in B_6^{(\tau)}$. Thus $B_6^{(\tau)}$ is a train algebra in the sense of Lyubich and satisfies \eqref{eq:T} with the polynomial $X(X-1)(X-\tfrac12)^5$. This polynomial is the principal train polynomial of $B_6''$, whose rank is $7$; for $B_6'$ the rank is $6$, with principal train polynomial $X(X-1)(X-\tfrac12)^4$, so that the identity of degree $7$ is not minimal in that case.
\item $\mathfrak S$ is neither nilpotent nor power-associative, and $B_6^{(\tau)}$ is not genetic, over $\K$ or over any algebraic extension of $\K$.
\item $B_6''$ is generated by $e$. $B_6'$ is generated by $e$ and $y$, and is not monogenic: $\dim\langle x\rangle_{\rm alg}\le5$ for every $x\in B_6'$.
\item For $x=e+u\in\Ho$ one has $x^2=e+\tau y+u+u^2$; hence $x^{[k+1]}=e+u_k$, where $u_0=u$ and $u_{k+1}=u_k+\tau y+u_k^2$.
\end{enumerate}
\end{lemma}

\begin{proof}
(i) From \eqref{eq:Sut}: $L_uy=\alpha v+(\beta+\delta)p-\varphi q$, $L_uv=\alpha p+\gamma q+\delta r$, $L_up=\beta q$, $L_uq=\alpha p+\beta r$, $L_ur=-\alpha q$. This gives the assertions on $L_u$. Moreover, $M(\alpha,\beta)^3=0$ by the proof of \cite[Prop.~5.2]{PZ1}, so $(L_u|_{\mathfrak S})^5=0$ (two steps from $\mathfrak S$ to $W$, three inside $W$). The formula for $u^2$ is read off from \eqref{eq:Sut}.

(ii) Let $a=\omega(x)$ and $x=ae+u$ with $u\in \mathfrak S$. Then $L_x|_{\mathfrak S}=\tfrac a2\mathrm{id}+L_u|_{\mathfrak S}$ with $L_u|_{\mathfrak S}$ nilpotent, so $\det(\lambda-L_x|_{\mathfrak S})=(\lambda-\tfrac a2)^5$, and \cite[Lemma~3.6]{PZ1} applies. For the rank, let $x=e+u\in\Ho$; then $d(x)=\tau y+u^2$ and $M_x-\tfrac12=L_u|_{\mathfrak S}$, so that $(M_x-\tfrac12)^kd(x)=\tau L_u^ky+u^{k+2}$. For $\tau=0$: $u^6=L_u^5u=0$ gives $(X-\tfrac12)^4\in I$, while $u=y+v$ has $u^2=v+2p$, $u^3=p+2q$, $u^4=2p+q+2r$, $u^5=p+r\neq0$, so $(X-\tfrac12)^3\notin I$ and the rank is $6$ by \cite[Lemma~3.7]{PZ1}. For $\tau=1$: $(X-\tfrac12)^5\in I$ by (i), and for $u=y+v$ one finds $L_uy=v+p$, $L_u^2y=p+q$, $L_u^3y=p+q+r$, $L_u^4y=p+r$ and $u^6=0$, so $(M_x-\tfrac12)^4d(x)=p+r\ne0$ and the rank is $7$.

(iii) $y(vp)=yq=p$, so $L_yL_v$ has the eigenvalue $1$; since $y,v\in\mathfrak S$, \cite[Lemma~3.1]{PZ1} applies, and $B_6^{(\tau)}$ is not genetic; $\mathfrak S$ is not nilpotent. For $u=y+v$, $(u^2)^2=(v+2p)^2=4q\ne u^4$.

(iv) By \cite[Prop.~3.3(ii)]{PZ1}, $\langle e\rangle_{\rm alg}=\K e\oplus \mathfrak S[D,\tau y]$. For $\tau=1$, $\mathfrak S[D,y]$ contains $y$, hence equals $\mathfrak S$. For $\tau=0$, let $x=e+u$ with $u\in \mathfrak S$ (every element of nonzero weight is a multiple of such an $x$, and $\langle x\rangle_{\rm alg}\subseteq \mathfrak S$ if $\omega(x)=0$). Since $x^2=x+u^2$ and $xb=\tfrac12b+ub$ for $b\in \mathfrak S$, one has $\langle x\rangle_{\rm alg}=\K x\oplus R$, where $R$ is the smallest subalgebra of $\mathfrak S$ containing $u^2$ and stable under $L_u$; as $\mathfrak S^2=\K v\oplus W$ is an ideal of $\mathfrak S$ containing $u^2$, $R\subseteq \mathfrak S^2$ and $\dim\langle x\rangle_{\rm alg}\le5$. Finally $e$ and $y$ generate $B_6'$, as $y$ generates $\mathfrak S$.

(v) $x^2=e^2+2eu+u^2=e+\tau y+u+u^2$.
\end{proof}

\begin{theorem}\label{thm:main7}
\begin{enumerate}[label=(\alph*)]
\item The train algebra $B_6'$ in the sense of Lyubich does not satisfy \eqref{eq:PLT}, over any infinite field $\K$ of characteristic $\ne2$.
\item If $\operatorname{char}\K=0$, no algebra $B_6^{(\tau)}$, $\tau\in\K$, satisfies \eqref{eq:PLT}; in particular the monogenic train algebra $B_6''$ does not.
\end{enumerate}
\end{theorem}

\subsubsection*{The coordinate recursion.}
Fix $\tau\in\K$ and let $x=e+\alpha y\in\Ho$, $\alpha\in\K$. By Lemma~\ref{lem:A6}(v),
\begin{equation}\label{eq:7}
x^{[k+1]}=e+u_k,\qquad u_k=\alpha_ky+\beta_kv+\gamma_kp+\delta_kq+\varphi_kr\quad(k\ge0),
\end{equation}
and by Lemma~\ref{lem:A6}(i) the coordinates satisfy, with $(\Delta s)_k=s_{k+1}-s_k$,
\begin{equation}\label{eq:8}
\alpha_k=\alpha+k\tau,\quad \Delta\beta_k=\alpha_k^2,\quad \Delta\gamma_k=2\alpha_k(\beta_k+\delta_k),\quad
\Delta\delta_k=2(\beta_k\gamma_k-\alpha_k\varphi_k),\quad \Delta\varphi_k=2\beta_k\delta_k,
\end{equation}
with $\beta_0=\gamma_0=\delta_0=\varphi_0=0$. We regard $\alpha$ as an indeterminate: the recursion \eqref{eq:8} defines $\alpha_k,\beta_k,\gamma_k,\delta_k,\varphi_k$ as elements of $\K[\alpha]$, and for $a\in\K$ their values at $\alpha=a$ are the coordinates of $(e+ay)^{[k+1]}$. Since $\K$ is infinite, these polynomials are determined by their values. We write $\deg$ for the degree in $\alpha$ (with $\deg0=-\infty$) and $\lc$ for the leading coefficient; thus $\deg\alpha_k=1$, $\lc(\alpha_k)=1$, and $\deg\beta_k=2$, $\lc(\beta_k)=k$ for $k\ge1$ if $\operatorname{char}\K=0$. Note that $\beta_k=\sum_{j<k}\alpha_j^2$.

Two applications of \eqref{eq:8} give
\[
\Delta^2\delta_k=2(\beta_{k+1}\gamma_{k+1}-\beta_k\gamma_k)-2(\alpha_{k+1}\varphi_{k+1}-\alpha_k\varphi_k)
=2\alpha_k^2\gamma_{k+1}+4\alpha_k\beta_k^2-2\tau\varphi_{k+1},
\]
because $\beta_{k+1}\gamma_{k+1}-\beta_k\gamma_k=\alpha_k^2\gamma_{k+1}+\beta_k\Delta\gamma_k=\alpha_k^2\gamma_{k+1}+2\alpha_k\beta_k(\beta_k+\delta_k)$ and $\alpha_{k+1}\varphi_{k+1}-\alpha_k\varphi_k=\tau\varphi_{k+1}+\alpha_k\Delta\varphi_k=\tau\varphi_{k+1}+2\alpha_k\beta_k\delta_k$, so that the terms $\pm4\alpha_k\beta_k\delta_k$ cancel. Differencing once more, with $\Delta(\alpha_k^2\gamma_{k+1})=\alpha_k^2\Delta\gamma_{k+1}+\tau(2\alpha_k+\tau)\gamma_{k+2}$ and $\Delta(\alpha_k\beta_k^2)=\alpha_k^3(\beta_{k+1}+\beta_k)+\tau\beta_{k+1}^2$, we obtain
\begin{equation}\label{eq:9}
\Delta^3\delta_k=4\alpha_k^2\alpha_{k+1}\,\delta_{k+1}+R_k,
\end{equation}
\[
R_k=4\alpha_k^2\alpha_{k+1}\beta_{k+1}+4\alpha_k^3(\beta_{k+1}+\beta_k)
+\tau\bigl[\,2(2\alpha_k+\tau)\gamma_{k+2}+4\beta_{k+1}^2-4\beta_{k+1}\delta_{k+1}\bigr].
\]

Finally, if $B_6^{(\tau)}$ satisfies \eqref{eq:PLT} with $C=T^m+c_1T^{m-1}+\dots+c_m$, then for every $\alpha\in\K$ the $q$-coordinates satisfy
\begin{equation}\label{eq:10}
\delta_{k+m}=-\sum_{i=1}^{m}c_i\,\delta_{k+m-i}\qquad(k\ge0),
\end{equation}
since $(\delta_k)_{k\ge0}$ is a coordinate of the sequence $(x^{[k+1]})_{k\ge0}$; as $\K$ is infinite, \eqref{eq:10} is an identity in $\K[\alpha]$.

\begin{proof}[Proof of (a)]
Here $\tau=0$, so $\alpha_k=\alpha$, $\beta_k=k\alpha^2$, and $R_k=4\alpha^3(2\beta_{k+1}+\beta_k)=4\alpha^3(3\beta_k+2\alpha^2)$ is an affine function of $k$, annihilated by $\Delta^2$. Identity \eqref{eq:9} gives, for each fixed $\alpha\in\K$, $(\E-1)^2\Pi_\alpha(\E)\,\delta=0$ with
\[
\Pi_\alpha(X)=(X-1)^3-4\alpha^3X .
\]
Suppose $B_6'$ satisfies \eqref{eq:PLT} with $C$ as in \eqref{eq:10}. Then $C(\E)\delta=0$. For $\alpha\in\K\setminus\{0\}$ the set $\{P\in\K[X]:P(\E)\delta=0\}$ is an ideal of $\K[X]$ containing $C$ and $(X-1)^2\Pi_\alpha$; let $m_\alpha$ be its monic generator, so $m_\alpha\mid C$ and $m_\alpha\mid(X-1)^2\Pi_\alpha$. If $m_\alpha$ and $\Pi_\alpha$ were coprime, $m_\alpha$ would divide $(X-1)^2$, so that $\Delta^2\delta=0$ and $\delta_3=2\delta_2-\delta_1=0$. But $\delta_1=\delta_2=0$ and $\gamma_2=2\alpha^3$, so that $\delta_3=\delta_2+2\beta_2\gamma_2=8\alpha^5\ne0$ for $\alpha\ne0$, as $\operatorname{char}\K\ne2$. Hence $m_\alpha$, and therefore $C$, has a common root $\xi_\alpha\in\Kb$ with $\Pi_\alpha$.

Now $\Pi_\alpha(0)=-1$, so $\xi_\alpha\ne0$. If $\alpha,\alpha'\in\K\setminus\{0\}$ and $\alpha^3\ne(\alpha')^3$, then $\Pi_\alpha$ and $\Pi_{\alpha'}$ have no common root: such a root $\xi$ would satisfy $4\alpha^3\xi=(\xi-1)^3=4(\alpha')^3\xi$, hence $\xi=0$ (as $\operatorname{char}\K\ne2$), a contradiction. Since $\K$ is infinite and every element of $\K$ has at most $3$ cube roots in $\K$ (in any characteristic), $\alpha^3$ takes infinitely many values. It follows that the nonzero polynomial $C$ would have infinitely many distinct roots in $\Kb$, which is impossible.
\end{proof}

\begin{proof}[Proof of (b)]
Let $\operatorname{char}\K=0$. By \eqref{eq:10} and induction on $k$, \eqref{eq:PLT} would give \[\deg\delta_k\le\max(\deg\delta_0,\dots,\deg\delta_{m-1})\quad\text{for all }k;\] so it suffices to show that $\deg\delta_k$ is unbounded.

Put $D_k=\max(2,\deg\delta_0,\dots,\deg\delta_k)$, a non-decreasing sequence. By \eqref{eq:8}, $\deg\Delta\gamma_k\le1+\max(2,\deg\delta_k)\le1+D_k$ and $\deg\Delta\varphi_k\le2+D_k$; summing over $k$,
\[
\deg\gamma_{k+1}\le1+D_k,\qquad\deg\varphi_{k+1}\le2+D_k .
\]
Hence, in \eqref{eq:9}, $\deg R_k\le\max(5,\,2+D_{k+1})=2+D_{k+1}$ as soon as $D_{k+1}\ge3$, whereas the term $4\alpha_k^2\alpha_{k+1}\delta_{k+1}$ has degree exactly $3+\deg\delta_{k+1}$ and leading coefficient $4\lc(\delta_{k+1})$.

We claim that, for every $j\ge1$,
\[
\deg\delta_{2j+1}=\deg\delta_{2j+2}=3j+2,\quad\text{and }\lc(\delta_{2j+1}),\ \lc(\delta_{2j+2})\text{ are positive integers.}
\]
For $j=1$: $\delta_1=\delta_2=0$, $\gamma_2=2\alpha_1(\beta_1+\delta_1)=2\alpha_1\alpha_0^2$ has degree $3$ with leading coefficient $2$; $\delta_3=2\beta_2\gamma_2=8\alpha^5+\cdots$, $\varphi_3=0$, $\gamma_3=6\alpha^3+\cdots$ and $\delta_4=\delta_3+2\beta_3\gamma_3=44\alpha^5+\cdots$. (Exact values: $\lc(\delta_3)=8$, $\lc(\delta_4)=44$, and the next ones are $32,272,128,1472,\dots$; this was checked by computer algebra.) Assume the claim for $j$, so that $D_{2j+2}=3j+2$, and write \eqref{eq:9} as
\[
\delta_{k+3}=3\delta_{k+2}-3\delta_{k+1}+\delta_k+4\alpha_k^2\alpha_{k+1}\delta_{k+1}+R_k .
\]
For $k=2j$ the fourth term has degree $3j+5$, and the other terms have degree at most $3j+4$; so $\deg\delta_{2j+3}=3j+5$ and $\lc(\delta_{2j+3})=4\lc(\delta_{2j+1})>0$. For $k=2j+1$ the terms of degree $3j+5$ are $3\delta_{2j+3}$ and $4\alpha_k^2\alpha_{k+1}\delta_{2j+2}$, both with positive leading coefficients, and the remaining terms have degree at most $3j+4$; so $\deg\delta_{2j+4}=3j+5$ and $\lc(\delta_{2j+4})=3\lc(\delta_{2j+3})+4\lc(\delta_{2j+2})$, a positive integer. This proves the claim, hence $\deg\delta_k\to\infty$.
\end{proof}

\section{Plenary train roots when an idempotent exists}\label{sec:linear}

The following statement is the special case of \cite[Theorem~1.2]{FM07} that we need. We include a proof, which is valid over any infinite field.

\begin{theorem}\label{thm:eigen}
Let $V$ be a finite-dimensional vector space over $\K$, let $F\colon V\to V$ be a locally finite polynomial map with $F(0)=0$, let $L=dF(0)$ be its linear part and let $\lambda_1,\dots,\lambda_n\in\Kb$ be the eigenvalues of $L$. Put $d=\max_k\deg F^k$. Then every root of the minimal vanishing polynomial $p_F$ of $F$ is of the form $\lambda^\alpha=\lambda_1^{\alpha_1}\cdots\lambda_n^{\alpha_n}$ with $\alpha\in\N^n$, $1\le|\alpha|\le d$.
\end{theorem}

\begin{proof}
We may assume $\K=\Kb$. Indeed, extending scalars changes neither the polynomial map $F$ (hence neither $L$ nor $d$) nor $p_F$. The relations $\sum_kp_kF^k=0$ form a system of linear equations in the $p_k$ with coefficients in $\K$. Its solution space over $\Kb$ is spanned by the solutions over $\K$. Let $R=\K[V]$ be the ring of polynomial functions on $V$, $\mathfrak m\subset R$ the ideal of functions vanishing at $0$, and $F^\#\colon R\to R$, $f\mapsto f\circ F$, a ring endomorphism. Since $F(0)=0$, $F^\#(\mathfrak m)\subseteq\mathfrak m$, hence $F^\#(\mathfrak m^j)\subseteq\mathfrak m^j$ for all $j$. Write $F=L+G$ with all coordinates of $G$ in $\mathfrak m^2$, so that $\ell\circ F=\ell\circ L+\ell\circ G$ with $\ell\circ G\in\mathfrak m^2$ for every linear form $\ell$. An element $f\in\mathfrak m^j$ is a sum of products $\ell_1\cdots\ell_jh$ with $\ell_i$ linear forms and $h\in R$. In the expansion of $(\ell_1\circ F)\cdots(\ell_j\circ F)(h\circ F)$, every term containing a factor $\ell_i\circ G$ lies in $\mathfrak m^{j+1}$. The remaining term $(\ell_1\circ L)\cdots(\ell_j\circ L)(h\circ F)$ is congruent to $(\ell_1\circ L)\cdots(\ell_j\circ L)(h\circ L)$ modulo $\mathfrak m^{j+1}$, because $h\circ F-h\circ L$ vanishes at $0$. Hence $F^\#f\equiv f\circ L\pmod{\mathfrak m^{j+1}}$ for $f\in\mathfrak m^j$. It follows that the operator induced by $F^\#$ on $\mathfrak m^j/\mathfrak m^{j+1}\cong\Sym^j(V^*)$ is $\Sym^j(L^{\mathsf T})$, whose eigenvalues are the products $\lambda^\alpha$ with $|\alpha|=j$ (triangularise $L^{\mathsf T}$).

Let $x_1,\dots,x_n\in\mathfrak m$ be the coordinate functions and let $W\subseteq R$ be the $\K[F^\#]$-submodule generated by them. For $p\in\K[T]$ we have $p(F)=0$ if and only if $p(F^\#)x_i=\sum_kp_k\,x_i\circ F^k=0$ for all $i$, i.e.\ if and only if $p(F^\#)=0$ on $W$. Thus $W$ is finite-dimensional, and the minimal polynomial of $F^\#|_W$ is $p_F$. All elements of $W$ have degree $\le d$, so $W\cap\mathfrak m^{d+1}=0$. The subspaces $W\cap\mathfrak m^j$ are $F^\#$-stable, and $(W\cap\mathfrak m^j)/(W\cap\mathfrak m^{j+1})$ embeds $F^\#$-equivariantly into $\mathfrak m^j/\mathfrak m^{j+1}$. Hence every eigenvalue of $F^\#|_W$ is an eigenvalue of $\Sym^j(L^{\mathsf T})$ for some $1\le j\le d$, and the roots of $p_F$ are of the stated form.
\end{proof}

We now apply Theorem~\ref{thm:eigen} to the squaring map $\Phi$ at an idempotent: the eigenvalues $2\rho_i$ of its linear part then constrain the plenary train roots.

\begin{theorem}\label{thm:roots}
Let $A$ be a plenary train algebra over $\K$ with an idempotent $e$ of weight one, let $\rho_1,\dots,\rho_n$ be the eigenvalues of $E=L_e|_N$ in $\Kb$, and let $d=\max_k\deg\Phi^k$, where $\Phi(u)=2Eu+u^2$ is the map \eqref{eq:Phi} associated with $e$. Then every plenary train root of $A$ is $1$ or of the form $(2\rho_1)^{a_1}\cdots(2\rho_n)^{a_n}$ with $1\le\sum a_i\le d$. If moreover $A$ is a principal train algebra with principal train polynomial $X(X-1)Q(X)$, then $2\rho_i\in\{1\}\cup\{2\gamma:Q(\gamma)=0\}$ for every $i$, so that every plenary train root is $1$ or a product of doubled roots of $Q$.
\end{theorem}

\begin{proof}
Since $e^2=e$, $\Phi(u)=2Eu+u^2$, so $\Phi(0)=0$ and $d\Phi(0)=2E$ has the eigenvalues $2\rho_i$. By Proposition~\ref{prop:LF}, $\Phi$ is locally finite with $d<\infty$ and $C_A=\lcm(T-1,p_\Phi)$. Theorem~\ref{thm:eigen} gives the first assertion, and Lemma~\ref{lem:eigen} the second.
\end{proof}

In particular, when all the $2\rho_i$ lie in $\{0,1\}$, every plenary train root is $0$ or $1$, and the plenary powers can be described explicitly. More precisely:

\begin{corollary}\label{cor:unipotent}
Let $A$ be a plenary train algebra with an idempotent $e$ of weight one such that all eigenvalues of $L_e|_N$ lie in $\{0,\frac12\}$ (for a principal train algebra: all roots of $Q$ lie in $\{0,\frac12\}$). Then $C_A=T^a(T-1)^b$ for some $a,b$, and for every $x\in\Ho$ there are $w_0,\dots,w_{b-1}\in A$ with $x^{[k+1]}=\sum_{j<b}\binom kj w_j$ for all $k\ge a$. If $\frac12$ is the only eigenvalue of $L_e|_N$, then $C_A=(T-1)^b$ and the formula holds for all $k\ge0$.
\end{corollary}

\begin{proof}
By Theorem~\ref{thm:roots} the plenary train roots lie in $\{0,1\}$. A sequence annihilated by $\E^a(\E-1)^b$ satisfies $(\E-1)^bs=0$ from index $a$ on. By Newton's forward difference formula, $s_{a+m}=\sum_{j<b}\binom mj(\E-1)^js_a$ for all $m\ge0$. For $k\ge a$ the right-hand side is a polynomial in $k$ of degree $<b$ with coefficients in $A$, hence can be rewritten as $\sum_{j<b}\binom kj w_j$ with $w_j\in A$, because $\binom{k-a}{j}=\sum_i\binom{-a}{j-i}\binom ki$ (Vandermonde's identity). If $a=0$, no rewriting is needed.
\end{proof}

If moreover $\frac12$ is the only eigenvalue of $L_e|_N$, then $\Phi$ is \emph{unipotent} in the terminology of \cite[Definition~2.1]{FM07}. This means that $\Phi^\#$ is unipotent on every finite-dimensional stable subspace. Equivalently, $p_\Phi=(T-1)^b$, or the sequence $(\Phi^k)_k$ is polynomial in $k$. Over $\mathbb C$, the exponential map is a bijection from the locally nilpotent derivations onto the unipotent polynomial automorphisms \cite[Theorem~2.3]{FM07}. For example, let $\operatorname{char}\K=0$ and consider the algebra $B_6'$ of \S\ref{ssec:B6}. Its idempotent $e$ satisfies $2L_e|_N=\mathrm{id}$, so \eqref{eq:PLT} would force all coordinates of $x^{[k]}$ to be polynomials in $k$. This is incompatible with the identity $(\Delta^3-4\E)\delta_k=12k+8$ satisfied by the $q$-coordinate of $(e+y)^{[k+1]}$ (see \eqref{eq:9}). Indeed, the only polynomial solution of this identity is $\delta_k=1-3k$, whereas $\delta_0=0$. The monogenic algebra $B_6''$ has no idempotent of weight one: for $x=e+u$, the $y$-coordinate of $x^2-x=y+u^2$ is $1$. For this algebra, we use instead the degree criterion of Proposition~\ref{prop:LF}(ii).

\section{A plenary train algebra without idempotent}\label{sec:example}

Let $A=B_5$ be the algebra with basis $e,n,p,q,r$ and multiplication
\[
e^2=e+n,\quad en=\tfrac12n+p,\quad ep=\tfrac12p+q,\quad eq=\tfrac12q+r,\quad er=\tfrac12r,\quad nq=p,\quad nr=-q,
\]
all other products of basis vectors being zero; $\omega(e)=1$, $\omega(n)=\omega(p)=\omega(q)=\omega(r)=0$. It is a five-dimensional analogue of the algebra $B_6''$ of \S\ref{ssec:B6} (not to be confused with $A_5(\tfrac12)$ of \S\ref{sec:nonplenary}, which is a different algebra with $en=\tfrac12n+p$ but $ep=q$, $eq=r$, $er=0$). Its weight-zero ideal $N=\spn\{n,p,q,r\}$ is isomorphic to that of the algebra $A_5$ of \cite{PZ1}, and $L_e|_N=\frac12+S$ with $S\colon n\mapsto p\mapsto q\mapsto r\mapsto0$.

\begin{theorem}\label{thm:A5h}
Over any infinite field $\K$ of characteristic $\ne2$, the algebra $A=B_5$ has the following properties.
\begin{enumerate}[label=(\roman*)]
\item $N$ is nilpotent, $u^4=0$ for all $u\in N$, and $A$ is generated by $e$ (monogenic).
\item $A$ is a principal train algebra of rank $6$ with principal train polynomial $X(X-1)(X-\frac12)^4$, and a train algebra in the sense of Lyubich: $\chi_{L_x}(\lambda)=(\lambda-\omega(x))(\lambda-\frac12\omega(x))^4$ for all $x\in A$. It is not genetic.
\item $A$ has no idempotent of weight one.
\item $A$ is a plenary train algebra: $C_A$ divides $(T-1)^4g(T)^2$, $g(T)=T^3-3T^2+7T-1$, and $C_A$ has a root which is a root of $g$. If $\operatorname{char}\K=0$, none of the roots of $g$ lies in $\{0\}\cup\{2^m:m\ge0\}$; in particular the plenary train roots of $A$ are not all products of doubled roots of its principal train polynomial. (A direct computation in exact arithmetic gives: $C_A=(T-1)^3g(T)^2$ if $\operatorname{char}\K\ne43$; in characteristic $43$, $g=(T-21)^2(T-4)$ and $C_A=(T-1)^3(T-21)^3(T-4)^2$.)
\end{enumerate}
\end{theorem}

\begin{proof}
(i) $N^2=\spn\{p,q\}$, $N^2N=\spn\{qn\}=\K p$ and $pN=0$, so $N$ is nilpotent. For $u=\alpha n+\beta p+\gamma q+\delta r$ one computes $u^2=2\alpha\gamma p-2\alpha\delta q$, $u^3=u^2u=-2\alpha\delta\,(q\cdot u)=-2\alpha^2\delta\,p$ (as $p\cdot u=0$ and $q\cdot u=\alpha p$) and $u^4=-2\alpha^2\delta\,(p\cdot u)=0$. The subalgebra generated by $e$ contains $n=e^2-e$, $p=en-\frac12n$, $q=ep-\frac12p$, $r=eq-\frac12q$.

(ii) For $x=e+u$, $u$ as above, $M_x-\frac12=S+\Lambda_u$, where $\Lambda_un=\gamma p-\delta q$, $\Lambda_up=0$, $\Lambda_uq=\alpha p$, $\Lambda_ur=-\alpha q$. Thus $S+\Lambda_u$ maps $n\mapsto(1+\gamma)p-\delta q$ and preserves $W=\spn\{p,q,r\}$, acting there by $p\mapsto q$, $q\mapsto\alpha p+r$, $r\mapsto-\alpha q$; the matrix $\mathbf M$ of this action satisfies $\mathbf M^2\colon p\mapsto\alpha p+r,\ q\mapsto0,\ r\mapsto-\alpha^2p-\alpha r$ and $\mathbf M^3=0$. Hence $(M_x-\frac12)^4=0$ on $N$ for every $x\in\Ho$, so $(X-\frac12)^4\in I$ and, by Lemma~\ref{lem:train}, \eqref{eq:T} holds with principal train polynomial $X(X-1)(X-\frac12)^4$. In addition, $(M_e-\frac12)^3d(e)=S^3n=r\ne0$, so $(X-\frac12)^3\notin I$; since the monic generator $Q_0$ of $I$ divides $(X-\frac12)^4$, $Q_0=(X-\frac12)^4$ and the rank is $6$. Since $M_x-\frac12$ is nilpotent, $\det(\lambda-M_x)=(\lambda-\frac12)^4$ for all $x\in\Ho$, and $L_x$ induces the multiplication by $1$ on $A/N$; the formula for $\chi_{L_x}$ on $\Ho$ follows, and on $A$ by homogeneity \cite[Remark~3.10]{PZ1}. Finally $L_nL_e\,p=L_n(\frac12p+q)=nq=p$, so the operator $L_nL_e$, with a factor of weight zero, has the eigenvalue $1$; by \cite[Lemma~3.1]{PZ1}, $A$ is not genetic.

(iii) For $x=e+u$, the $n$-coordinate of $x^2-x=n+2Su+u^2$ is $1$, because $Su\in W$ and $u^2\in W$.

(iv) With $u=\alpha n+\beta p+\gamma q+\delta r$ we have $2Eu=\alpha n+(2\alpha+\beta)p+(2\beta+\gamma)q+(2\gamma+\delta)r$, hence
\[
\Phi(\alpha,\beta,\gamma,\delta)=\bigl(\alpha+1,\ \beta+2\alpha+2\alpha\gamma,\ \gamma+2\beta-2\alpha\delta,\ \delta+2\gamma\bigr).
\]
Write $(\alpha_k,\beta_k,\gamma_k,\delta_k)=\Phi^k(u)$, the coordinates of $x^{[k+1]}$, and $\Delta=\E-1$. Then $\alpha_k=\alpha+k$ and
\[
\Delta\delta_k=2\gamma_k,\qquad \Delta\gamma_k=2\beta_k-2\alpha_k\delta_k,\qquad \Delta\beta_k=2\alpha_k(1+\gamma_k).
\]
Hence $\Delta^2\delta_k=4\beta_k-4\alpha_k\delta_k$ and, using $\alpha_{k+1}\delta_{k+1}-\alpha_k\delta_k=\alpha_k\Delta\delta_k+\delta_{k+1}=2\alpha_k\gamma_k+\delta_{k+1}$,
\[
\Delta^3\delta_k=8\alpha_k(1+\gamma_k)-4(2\alpha_k\gamma_k+\delta_{k+1})=8\alpha_k-4\delta_{k+1},
\]
that is,
\begin{equation}\label{eq:A5h}
(\Delta^3+4\E)\,\delta_k=8(\alpha+k)\qquad(k\ge0).
\end{equation}
As $\Delta^3+4\E=\E^3-3\E^2+7\E-1=g(\E)$ and $(\E-1)^2$ annihilates the right-hand side, $(\E-1)^2g(\E)\delta=0$. Then $\gamma=\frac12\Delta\delta$ is annihilated by the same operator, $\alpha_k=\alpha+k$ by $(\E-1)^2$, and $\beta_k=\frac12\Delta\gamma_k+\alpha_k\delta_k$ by $(\E-1)^4g(\E)^2$ (Lemma~\ref{lem:mult} applied to $(k\delta_k)$, together with $(\E-1)^2g(\E)$ for $\alpha\delta_k$ and $\frac12\Delta\gamma_k$). So all coordinates of $(x^{[k+1]})_k$ are annihilated by $(\E-1)^4g(\E)^2$: $A$ is a plenary train algebra and $C_A\mid(T-1)^4g^2$.

Suppose that all roots of $C_A$ were equal to $1$, i.e.\ $(\E-1)^b\delta=0$ for some $b$ and every $x\in\Ho$. Since $g(1)=4\ne0$, the polynomials $g$ and $(T-1)^b$ are coprime: $ag+b_1(T-1)^b=1$ for some $a,b_1\in\K[T]$. Applying $a(\E)$ to \eqref{eq:A5h} gives
\[
\delta_k=a(\E)g(\E)\delta_k+b_1(\E)(\E-1)^b\delta_k=8\,a(\E)(\alpha+k)=8a(1)(\alpha+k)+8a'(1),
\]
an affine function of $k$, so that $\Delta^2\delta_k=0$ for all $k$. But $\Delta^2\delta_0=4\beta-4\alpha\delta$, which equals $4\ne0$ for $x=e+p$. Hence $C_A$ has a root different from $1$, which must be a root of $g$. If $\operatorname{char}\K=0$, a root of $g$ equal to $0$ or to a power $2^m$, $m\ge0$, would be a rational root of the monic integer polynomial $g$, hence an integer dividing $g(0)=-1$, i.e.\ $\pm1$. But $g(1)=4$ and $g(-1)=-12$, and $g(0)\ne0$. So no root of $g$ is $0$ or a power $2^m$. The doubled roots of the principal train polynomial $X(X-1)(X-\frac12)^4$ are $0$, $2$ and $1$. Their products are $0$ and the powers $2^m$, $m\ge0$. Since no root of $g$ is of this form, the last assertion follows. (Note that $g$ is irreducible over $\mathbb Q$: it is a cubic whose only possible rational roots are $\pm1$, and $g(\pm1)\ne0$.)
\end{proof}

\begin{corollary}\label{cor:GF}
The hypothesis that an idempotent of weight one exists cannot be removed from Theorem~\ref{thm:roots} (in characteristic $0$). Indeed, $B_5$ is a monogenic train algebra in the sense of Lyubich which is both principal and plenary train. Its plenary train roots are not all products of doubled principal train roots. Hence, Conjecture~2
holds for all principal train algebras which are plenary train \emph{and} possess an idempotent of weight one (Theorem~\ref{thm:roots}), and fails without the latter hypothesis.
\end{corollary}

We observe in passing that $B_5$ is not a backcrossing algebra: for $x=e+q$ one has $x^2-x=n+2r$ and $(x^2-x)^2=4nr=-4q\neq0$; this is consistent with \cite{BC24}. Note also that $1$ is a multiple root of $C_A$: the $n$-coordinate $\alpha+k$ of $x^{[k+1]}$ is a non-constant sequence, so $(T-1)^2$ divides $C_A$. Thus Theorem~\ref{thm:existence} does not apply to $B_5$. This is consistent with the absence of idempotents, but a multiple root $1$ does not by itself prevent idempotents (Example~\ref{ex:multiple}(b)).

\begin{remark}\label{rem:A5half}
Let $\operatorname{char}\K=0$. The algebra $A_5(\frac12)$ of \S\ref{sec:nonplenary} is another counterexample to Conjecture~2. Indeed, it is plenary train by Theorem~\ref{thm:A5eps}. In addition, it has no idempotent of weight one: by \eqref{eq:sq5} with $\rho=1$, the $n$-coordinate of $y^2-y$ is $1$ for every $y\in\Ho$. Let $c_k$ be the $q$-coordinate of $e^{[k]}$. The case $\rho=1$ of the proof of Theorem~\ref{thm:A5eps}, applied to $y=e$, gives $c_1=c_2=0$ and $c_{k+2}+4c_k=4(k-1)$. Hence
\[
c_k=\tfrac45k-\tfrac{28}{25}+\tfrac{3-4i}{50}(2i)^k+\tfrac{3+4i}{50}(-2i)^k\qquad(k\ge1),
\]
where $i\in\Kb$ and $i^2=-1$. Both coefficients $\frac{3\mp4i}{50}$ are nonzero. By Lemma~\ref{lem:seq}(i), $2i$ and $-2i$ are therefore plenary train roots of $A_5(\frac12)$. On the other hand, its principal train roots are $0$ and $\frac12$. So the products allowed by Conjecture~2 are $0$ and the powers $2^m$, $m\ge0$. Neither $2i$ nor $-2i$ is among them, since $(\pm2i)^2=-4$. In fact, an exact computation shows that the plenary train polynomial of $A_5(\frac12)$ is $T(T-1)^3(T^2+4)^2$.
\end{remark}

\begin{remark}[genetic algebras and small dimension]\label{rem:genetic}
Let $\operatorname{char}\K=0$. Although Conjecture~2 fails in general, it holds for every genetic algebra, even without an idempotent. For special train algebras with an idempotent, this goes back to Holgate \cite[Theorem~3]{Hol67}; he later noted that his argument covers genetic algebras and that the idempotent is superfluous \cite[p.~314]{Hol84}. For the sake of completeness, we provide a short proof. We may assume $\K=\Kb$. Indeed, by definition \cite{PZ1}, $A\otimes\Kb$ has a canonical basis with $c_0\in A$. Moreover, extending scalars does not change the principal train polynomial \cite[Remark~3.2(a)]{PZ1} nor, by the same argument, the plenary train polynomial $C_A$. Let $e=c_0,c_1,\dots,c_n$ be a canonical basis and put $F_i=\spn\{c_i,\dots,c_n\}$. Then $NF_i\subseteq F_{i+1}$ and $ec_i\in\lambda_ic_i+F_{i+1}$ for some $\lambda_i\in\K$; the scalars $\lambda_1,\dots,\lambda_n$ are the train roots of the genetic algebra $A$ \cite[\S2]{PZ1}. For $x\in\Ho$, let $y_i$ be the sequence of $c_i$-coordinates of $(x^{[k+1]})_{k\ge0}$. 
By \eqref{eq:Phi} applied to $u = x^{[k+1]}-e$ and the definition of the canonical basis,  $(\E-2\lambda_i)y_i$ is a polynomial in $y_1,\dots,y_{i-1}$, independent of $x$. When two sequences are multiplied, their roots are multiplied, by Lemma~\ref{lem:seq}(iii). Hence, by induction on $i$, the sequence $y_i$ is annihilated by a polynomial in $\E$, independent of $x$, whose roots are $1$ or products of $2\lambda_1,\dots,2\lambda_i$. Therefore, every plenary train root is $1$ or a product of the $2\lambda_j$. Now apply Lemma~\ref{lem:train} to $x=e+tc_i$, $t\in\K$. Modulo $F_{i+1}$, the coefficient of $t$ in $Q(M_x)d(x)=0$ is $Q(\lambda_i)(2\lambda_i-1)c_i$. Hence $\lambda_i=\frac12$ or $Q(\lambda_i)=0$, and Conjecture~2 follows.

By \cite[Theorem~A]{PZ1}, principal train algebras of dimension at most $4$ are genetic. It follows from the above argument that Conjecture~2 holds in these dimensions. Hence $5$ is also the least dimension of a counterexample; it is attained by $B_5$ and by $A_5(\frac12)$.
\end{remark}

\section{Idempotents from the plenary train polynomial}\label{sec:existence}

In this section we assume $\operatorname{char}\K=0$. Let $A$ be a plenary train algebra with plenary train polynomial $C=C_A$, and suppose that $1$ is a \emph{simple} root of $C$. Write $C=(T-1)C_1(T)$ with $C_1(1)\ne0$, and put $\pi(T)=C_1(1)^{-1}C_1(T)=\sum_k\pi_kT^k$. Then $\pi\equiv1\pmod{T-1}$ and $\pi\equiv0\pmod{C_1}$.
For $x\in\Ho$, let
\begin{equation}\label{eq:c}
c(x)=\sum_k\pi_k\,x^{[k+1]}\in A
\end{equation}
be the affine combination of plenary powers with the coefficients of $\pi$; it is obtained by applying $\pi(\E)$ to the plenary power sequence $s(x)=(x^{[k+1]})_{k\ge0}$. Note that $s(x)\in\ker C(\E)$ for every $x\in\Ho$.

Since $\pi(1)=1$, $c(x)\in\Ho$. By Lemma~\ref{lem:seq}(i) (applied over $\Kb$), $s(x)=s^{(1)}+\sum_{\lambda\in\mathcal R}s^{(\lambda)}$, where $\mathcal R$ is the set of roots of $C_1$ and $s^{(1)}$ is a constant sequence; as $\pi(\E)$ is the identity on constant sequences and annihilates $\ker C_1(\E)$, we have $\pi(\E)s(x)=s^{(1)}$, i.e.
\[
c(x)=\text{the constant term }s^{(1)}\text{ of the plenary sequence of }x,\qquad x^{[k+1]}=c(x)+\sum_{\lambda\in\mathcal R}s^{(\lambda)}_k .
\]
We also define the following element of $A\otimes\Kb$:
\begin{equation}\label{eq:defect}
P(x)=\sum_{(\lambda,\mu)\in\mathcal R^2,\ \lambda\mu=1}s^{(\lambda)}_0\,s^{(\mu)}_0\ \in A\otimes\Kb,
\end{equation}
the sum being over ordered pairs. Then $P(x)$ is a polynomial function of $x$ (that is, each coordinate of this vector is a polynomial function on the coordinates of $x$), since each component $s^{(\lambda)}_0$ is a fixed linear combination of $x^{[1]},\dots,x^{[\deg C]}$.

\begin{theorem}\label{thm:existence}
Let $\operatorname{char}\K=0$ and let $A$ be a plenary train algebra such that $1$ is a simple root of $C_A$.  Let $\mathcal R$ be the set of plenary train roots of $A$ different from $1$, that is, the roots of $C_1$. Then for every $x\in\Ho$:
\begin{enumerate}[label=(\roman*)]
\item $c(x)-c(x)^2=P(x)$; in particular $P(x)\in A$;
\item $c(x^2)=c(x)$, and $c(e)=e$ for every idempotent $e$ of weight one;
\item if $\lambda\mu\ne1$ for all $\lambda,\mu\in\mathcal R$, then $c(x)$ is an idempotent of weight one;
\item the set $\Idem(A)$ of idempotents of weight one equals $\{c(x):x\in\Ho,\ P(x)=0\}$. \\Consequently, $\Idem(A)\ne\emptyset$ if and only if $P$ has a zero on $\Ho$.
\end{enumerate}
The same statements hold over $\Kb$, with $\Ho$ and $\Idem$ taken in $A\otimes\Kb$ (note that $C_{A\otimes\Kb}=C_A$, since $\Ho$ is Zariski dense in $\Ho\otimes\Kb$, $\K$ being infinite).
\end{theorem}

\begin{proof}
(i): Put $c=c(x)$ and $w_k=x^{[k+1]}-c$, so that $c+w_{k+1}=x^{[k+2]}=(x^{[k+1]})^2=(c+w_k)^2$, i.e.
\begin{equation}\label{eq:square}
c+w_{k+1}=c^2+2c\,w_k+w_k^2\qquad(k\ge0).
\end{equation}
All terms here are $k$-th elements of sequences that lie in $\ker C''(\E)$ for some $C''$ (Lemma~\ref{lem:seq}(iii)).
Consider the projections of the sequences in both sides of the equality into their components of base $1$ in the sense of Lemma~\ref{lem:seq}(i). The sequence $w$ has no component of base $1$; by Lemma~\ref{lem:seq}(ii), neither do $(w_{k+1})_k=\E w$ and $(2cw_k)_k=L_{2c}w$. According to Lemma~\ref{lem:seq}(iii) the component of base $1$ of $(w_k^2)_k$ is $\sum_{\lambda\mu=1}s^{(\lambda)}s^{(\mu)}$, a sequence of the form $k\mapsto q(k)$ with $q$ a polynomial. Hence \eqref{eq:square} gives $c-c^2=q(k)$ for all $k$, so $q$ is constant and $c-c^2=q(0)=P(x)$. \\
(ii): $s(x^2)=\E s(x)$ has the same constant term.\\
(iii) is immediate from (i), as then $P\equiv0$. \\
(iv): if $P(x)=0$ then $c(x)$ is an idempotent by (i). Conversely, if $e$ is an idempotent of weight one, then $s(e)$ is constant, $c(e)=\pi(1) e = e$, and $P(e)=0$.
\end{proof}

\begin{remark}
Similar results have been obtained by Behn and Hentzel \cite{BH10}. They consider plenary train algebras of rank $n$, with $x^{[n]}=\sum_{i<n}\alpha_i\omega(x)^{2^{n-1}-2^{i-1}}x^{[i]}$. Then $C(T)=T^{n-1}-\sum_{i<n}\alpha_iT^{i-1}$ up to the normalisation of the index, and $C(1)=0$ because $\sum\alpha_i=1$. Their Theorem~2 states that if $(x^2-\omega(x)x)^2=0$ and $\lambda:=\sum_i(n-i)\alpha_i\ne0$, then $A$ has an idempotent, given as an explicit affine combination of the plenary powers of any $x\in\Ho$. In addition, their Theorem~5 states that if the nonzero plenary train roots $\lambda_1,\dots,\lambda_{n-1}$ are such that all products $\lambda_i\lambda_j$ are pairwise distinct, then $(x^2-\omega(x)x)^2=0$ and $A$ has idempotents. 

In our terms, $\lambda=C'(1)$, because $\sum_i\alpha_i=1$. So $\lambda\ne0$ means that $1$ is a simple root of $C$. Moreover, the identity $(x^2-\omega(x)x)^2=0$ implies $(x^{[i]}-x^{[j]})^2=0$ for all $i,j$ \cite[Lemma~1]{BH10}, i.e.\ $x^{[i]}x^{[j]}=\frac12(x^{[i+1]}+x^{[j+1]})$. This makes the squaring map affine along orbits and kills the terms of \eqref{eq:square} that could contribute to the defect. Now assume that all products $\lambda_i\lambda_j$ with $i\le j$ are pairwise distinct (squares included). As $1$ is one of the $\lambda_i$, no other $\lambda_j$ equals $1$, and no product of two roots different from $1$ equals $1$. Hence the hypothesis of Theorem~\ref{thm:existence}(iii) is satisfied. In contrast, Theorem~\ref{thm:existence}(iii) requires neither the products to be distinct nor the roots to be nonzero. For rank $4$, with plenary train roots $1,\lambda,\mu$, Behn and Hentzel \cite[Example~7]{BH10} quote a result of Labra and Suazo \cite{LS07}: the refined condition $(\lambda^2-1)(\mu^2-1)(\lambda\mu-1)\ne0$ suffices. This is exactly the hypothesis of Theorem~\ref{thm:existence}(iii).

For the rank-$3$ identity $x^{[3]}=\alpha\,\omega(x)^3x+(1-\alpha)\,\omega(x)^2x^{[2]}$ one has $C=(T-1)(T+\alpha)$, and Theorem~\ref{thm:existence}(iii) gives the idempotent $c(x)=(\alpha x+x^{[2]})/(1+\alpha)$ whenever $\alpha\ne\pm1$, including the case $\alpha=0$ in which $x^{[2]}$ is idempotent. This recovers Etherington's classical observation.
\end{remark}

\begin{example}[the algebra $A_4$ of \cite{PZ1} with $\mu=1$]\label{ex:A4}
Let $A_4$ have basis $e,w,z,y$ with $e^2=e+w$, $ew=w$, $ez=y$, $w^2=z$, all other products of basis vectors being zero. For $u=\alpha w+\beta z+\gamma y$ one finds $\Phi(u)=(1+2\alpha)w+\alpha^2z+2\beta y$, so the plenary sequence of $x=e+u$ has coordinates $\alpha_k=2^k(\alpha+1)-1$, $\beta_{k+1}=\alpha_k^2$, $\gamma_{k+1}=2\beta_k$: the bases are $4,2,1$ and $0$ (the latter with multiplicity $2$, from $\beta_0,\gamma_0$), and $C_{A_4}=T^2(T-1)(T-2)(T-4)$, $\pi=\frac13T^2(T-2)(T-4)$. Here $1$ is simple and there are no resonances, so Theorem~\ref{thm:existence}(iii) furnishes the idempotent $c(x)=\frac13(x^{[5]}-6x^{[4]}+8x^{[3]})=e-w+z+2y$ for every $x\in\Ho$; it is the unique idempotent of weight one.
\end{example}

\begin{example}[the algebra $A_5=A_5(0)$ of \cite{PZ1}]\label{ex:A5}
Let $A_5$ have basis $e,n,p,q,r$ with $e^2=e+n$, $en=p$, $ep=q$, $eq=r$, $nq=p$, $nr=-q$, other products of basis vectors being zero. By Remark~\ref{rem:A5A6}, $\Phi^4(u)=n+10p+4q+8r$ for all $u\in N$, and this point is fixed. Hence $C_{A_5}=T^4(T-1)$, $c(x)=x^{[5]}=e+n+10p+4q+8r$ is the unique idempotent of weight one, and Theorem~\ref{thm:existence}(iii) applies ($\mathcal R=\{0\}$).
\end{example}

\begin{example}[mutually inverse plenary train roots exist]\label{ex:resonance}
Let $A$ have basis $e,n,m,z$, with $n,m,z\in N$ and $e^2=e+d_1n+d_2m+d_3z$, $en=n$, $em=\frac14m$, $ez=\frac32z$, $nm=z$, other products of basis vectors being zero. For $u=\alpha n+\beta m+\gamma z$ one gets $\Phi(u)=(2\alpha+d_1)n+(\frac12\beta+d_2)m+(3\gamma+d_3+2\alpha\beta)z$. Writing $\alpha^*=-d_1$, $\beta^*=2d_2$, $a=\alpha-\alpha^*$, $b=\beta-\beta^*$, the plenary sequence is $\alpha_k=\alpha^*+2^ka$, $\beta_k=\beta^*+2^{-k}b$ and $\gamma_{k+1}=3\gamma_k+d_3+2\alpha_k\beta_k$. Thus, $C_A=(T-1)(T-2)(T-\frac12)(T-3)$, $1$ is a simple root, and $2\cdot\frac12=1$ is a resonance. The constant term is $c(x)=e+\alpha^*n+\beta^*m+\gamma_c z$, with
$\gamma_c=-\tfrac12\,(d_3+2\alpha^*\beta^*+2ab)$.
Hence $c(x)-c(x)^2=2ab\,z=P(x)$, in accordance with \eqref{eq:defect}.
Indeed, $s_0^{(2)}\in an+\K z$, $s_0^{(1/2)}\in bm+\K z$ and $zN=0$,
and there are two ordered pairs of roots with product~$1$.
So $c(x)$ is idempotent exactly when $ab=0$.
The algebra has a unique idempotent of weight one, namely
$e+\alpha^*n+\beta^*m-\tfrac12\,(d_3+2\alpha^*\beta^*)\,z$.
\end{example}

\begin{example}[$1$ a multiple root]\label{ex:multiple}
(a) The algebra with basis $e,n$, $e^2=e+n$, $en=\frac12n$, $n^2=0$ has $(e+\alpha n)^{[k]}=e+(\alpha+k-1)n$, so $C=(T-1)^2$, and no idempotent of weight one. (b) The algebra with basis $e,n,m$, $e^2=e$, $en=\frac12n$, $n^2=m$, $em=\frac12m$, $nm=m^2=0$ has $(e+\alpha n+\beta m)^{[k]}=e+\alpha n+(\beta+(k-1)\alpha^2)m$, so again $C=(T-1)^2$, but $e+\beta m$ is idempotent for every $\beta$. Hence when $1$ is a multiple root of $C_A$, the existence of idempotents is not determined by $C_A$. We emphasise that the multiplicity of $1$ measures the polynomial growth of the orbits, not the absence of fixed points.
\end{example}

\section{The trace form and the train property in the sense of Lyubich}\label{sec:lyubich}

In this section $A$ is a principal train algebra with principal train polynomial $X(X-1)Q(X)$, $Q$ minimal of degree $\delta$ (rank $\delta+2$), and we use the notation of \S\ref{sec:prelim} and \S\ref{sec:tools}. In particular $e\in\Ho$ is a fixed element, which is an idempotent only when this is stated. The linear form $\eta\colon N\to\K$, $\eta(u)=\tr(E\Lambda_u)=\tr_A(L_eL_u)$, is called the \emph{trace form} of $A$ at $e$ (the last equality holds because $L_eL_u$ maps $A$ into $N$, so its trace on $A$ is the trace of its restriction $E\Lambda_u$ to $N$).

Every train algebra in the sense of Lyubich is a principal train algebra, and we ask when the converse holds. The trace form $\eta$ is the first obstruction: it vanishes in the Lyubich case. We first record this and two further basic facts. We then show that $\eta=0$ under natural hypotheses on $E$ and in rank $4$. Next, we prove an operator identity which makes $\eta=0$ sufficient when $N$ is Engel and $\dim A\le6$. Finally, we show that the general question reduces, for the algebras of Guzzo, to the Engel problem for commutative right-nilalgebras.

\begin{proposition}\label{prop:lyubich-basic}
Let $A$ be a principal train algebra with weight-zero ideal $N=\ker\omega$.
\begin{enumerate}[label=(\roman*)]
\item If $A$ is a train algebra in the sense of Lyubich, then $N$ is Engel and $\tr(L_xL_u)=0$ for all $x\in A$, $u\in N$; in particular $\eta=0$.
\item If $N$ is Engel, then $\eta(u)=\tr(L_eL_u)$ does not depend on the choice of the element $e\in\Ho$.
\item If the rank of $A$ equals $\dim A+1$, then $A$ is a train algebra in the sense of Lyubich. \item If $N$ is Engel and the rank of $A$ equals $\dim A$, then $A$ is a train algebra in the sense of Lyubich.
\end{enumerate}
\end{proposition}

\begin{proof}
(i) For $u\in N$ we have $\chi_{L_u}=\chi_{L_0}=\lambda^{\dim A}$, so $L_u$ is nilpotent, that is, $N$ is Engel. Write $\chi_{L_z}(\lambda)=\sum_kc_k\,\omega(z)^k\lambda^{\dim A-k}$. The Newton identities give
\[
\tr(L_z^2)=(c_1^2-2c_2)\,\omega(z)^2 ,
\]
and polarising, $2\tr(L_xL_u)=2(c_1^2-2c_2)\,\omega(x)\omega(u)=0$ for $u\in N$, so $\tr(L_xL_u)=0$, since $\operatorname{char}\K\ne2$.\\  (ii) Every element of $\Ho$ has the form $e+v$ with $v\in N$, and $\tr(L_{e+v}L_u)=\eta(u)+\tr(\Lambda_v\Lambda_u)$ (as $L_vL_u$ maps $A$ into $N$) and $2\tr(\Lambda_v\Lambda_u)=\tr(\Lambda_{u+v}^2)-\tr(\Lambda_u^2)-\tr(\Lambda_v^2)=0$, because $\Lambda_w^2$ is nilpotent, hence traceless, for every $w\in N$. \\
(iii) Let $U\subseteq\Ho$ be the nonempty Zariski-open set of $x$ for which the minimal polynomial of $M_x$ on the cyclic subspace $C(x)=\K[M_x]d(x)$ equals $Q$ \cite[proof of Lemma~3.9]{PZ1}. For $x\in U$ we have $\dim C(x)=\delta$ and $\det(\lambda-M_x)=Q(\lambda)\,\bar\chi_x(\lambda)$, where $\bar\chi_x$, of degree $n-\delta$, is the characteristic polynomial of the operator induced by $M_x$ on $N/C(x)$. The rank is $\delta+2$ and $\dim A=n+1$, so the hypothesis means $\delta=n$. Then $\bar\chi_x=1$ and $\det(\lambda-M_x)=Q(\lambda)$ on $U$. The coefficients of $\det(\lambda-M_x)$ are polynomial functions of $x$, constant on the dense set $U$ of the irreducible variety $\Ho$, hence constant on $\Ho$, and $A$ is a train algebra in the sense of Lyubich by \cite[Remark~3.10]{PZ1}.\\
(iv) Now the hypothesis means $\delta=n-1$. With $U$ and $\bar\chi_x$ as in (iii), $\bar\chi_x$ has degree $1$, so $\bar\chi_x(\lambda)=\lambda-s_x$, where $s_x$ is the eigenvalue of the operator induced by $M_x$ on $N/C(x)$. Comparing traces gives $s_x=\tr M_x-\sum\text{roots of }Q$, the roots being counted with multiplicity. Now $\tr M_x=\tr E+\tr\Lambda_u=\tr E$, because $\Lambda_u$ is nilpotent ($N$ is Engel). Hence $s_x$ does not depend on $x$, so $\det(\lambda-M_x)=Q(\lambda)(\lambda-s_x)$ is constant on $U$, and we conclude as in (iii).
\end{proof}

By Proposition~\ref{prop:lyubich-basic}(i), the vanishing of $\eta$ is a necessary condition for the Lyubich property. We now study when it holds.

\subsection{The trace form at an idempotent}
We show that the trace form $\eta(u)=\tr(L_eL_u)$ vanishes when $N$ is Engel, under natural hypotheses on $E$, and also in rank~$4$, with one possible exception. Let $e$ be an idempotent of weight one. By Lemma~\ref{lem:eigen}, $(2E-1)Q(E)=0$. For $x=e+u$ the identity $Q(M_x)d(x)=0$ reads $Q(E+\Lambda_u)\bigl((2E-1)u+u^2\bigr)=0$, and its homogeneous component of degree two in $u$ is
\begin{gather}
Q(E)\,u^2+DQ(E)[\Lambda_u]\bigl((2E-1)u\bigr)=0,\label{eq:deg2}\\
DQ(E)[\Lambda]:=\sum_k q_k\sum_{i+j=k-1}E^i\Lambda E^j,\notag
\end{gather}
where $Q=\sum_kq_kX^k$.
For $c,r\in\Kb$ put $Q[c,r]=(Q(c)-Q(r))/(c-r)$ if $c\ne r$ and $Q[c,c]=Q'(c)$, so that $\sum_kq_k\sum_{i+j=k-1}c^ir^j=Q[c,r]$. The idea is to read \eqref{eq:deg2} one eigenspace of $E$ at a time: applying $\pi_c$ kills all cross terms except $r=c$, so that a single quadratic condition survives, namely $\pi_c(u\cdot u_c)=0$.

\begin{theorem}\label{thm:trace}
Let $A$ be a principal train algebra with an idempotent $e$ of weight one such that $E=L_e|_N$ is diagonalisable over $\Kb$ and every eigenvalue $c\ne\frac12$ of $E$ is a simple root of $Q$. If $N$ is Engel, then $\eta(u)=\tr(L_eL_u)=0$ for all $u\in N$.
\end{theorem}

\begin{proof}
Since $\K$ is infinite, the polynomial identities in $u$ used in this proof (\eqref{eq:deg2} and $\tr\Lambda_u=0$) remain valid over $\Kb$, so we may extend scalars to $\Kb$. Write $N=\bigoplus_cN_c$, where $N_c=\ker(E-c)$ is the eigenspace of $E$ for the eigenvalue $c$ (recall that $E$ is diagonalisable) and $\pi_c$ is the projection onto $N_c$ along the other eigenspaces. For $u\in N$, write $u=\sum_ru_r$ with $u_r=\pi_r(u)\in N_r$. Then $(2E-1)u=\sum_r(2r-1)u_r$ and $E^i\Lambda_uE^j(2E-1)u=\sum_r(2r-1)r^jE^i(u\cdot u_r)$, so that, since $\pi_cE^i=c^i\pi_c$,
\[
\pi_c\bigl(DQ(E)[\Lambda_u](2E-1)u\bigr)=\sum_r(2r-1)\,Q[c,r]\,\pi_c(u\cdot u_r).
\]
Let $c\ne\frac12$ be an eigenvalue of $E$. By Lemma~\ref{lem:eigen}, $c$ is a root of $Q$, simple by hypothesis. Apply $\pi_c$ to \eqref{eq:deg2}. The first term gives $Q(c)\pi_c(u^2)=0$. In the sum, the terms with $r\ne c$ vanish: if $r$ is a root of $Q$, then $Q[c,r]=-Q(r)/(c-r)=0$; if $r=\frac12$ is not a root of $Q$, then $2r-1=0$. Only $r=c$ remains, so $(2c-1)Q'(c)\,\pi_c(u\cdot u_c)=0$, hence $\pi_c(u\cdot u_c)=0$ for all $u\in N$.

Taking $u=u_c\in N_c$ gives $\pi_c(u_c^2)=0$, hence $\pi_c(N_cN_c)=0$ by polarisation (recall $\operatorname{char}\K\ne2$). Next, let $u=u_c+u_r$ with $r\ne c$. This gives $\pi_c(N_rN_c)=0$, so $\pi_c(N\cdot N_c)=0$. Thus the diagonal block $\pi_c\Lambda_u|_{N_c}$ of $\Lambda_u$ vanishes for every eigenvalue $c\ne\frac12$.

Consequently $\tr\Lambda_u=\tr(\pi_{1/2}\Lambda_u|_{N_{1/2}})$ (the only possibly nonzero diagonal block), and $\tr\Lambda_u=0$ because $N$ is Engel. Since $E=\sum_cc\,\pi_c$,
\[
\eta(u)=\tr(E\Lambda_u)=\sum_cc\,\tr(\pi_c\Lambda_u|_{N_c})=\tfrac12\tr(\pi_{1/2}\Lambda_u|_{N_{1/2}})=0.\qedhere
\]
\end{proof}

For rank $4$ we can also treat the degenerate cases. Then $Q=(X-a)(X-b)=X^2-sX+p$, $u^4=0$ on $N$, and \eqref{eq:deg2} reads
\begin{equation}\label{eq:deg2r4}
Q(E)u^2+(E\Lambda_u+\Lambda_uE-s\Lambda_u)(2E-1)u=0 .
\end{equation}

\begin{theorem}\label{thm:rank4}
Assume $\operatorname{char}\K\ne3$. Let $A$ be a principal train algebra of rank $4$, with principal train polynomial $X(X-1)(X-a)(X-b)$, possessing an idempotent $e$ of weight one, and assume that $N$ is Engel. Then $\eta=0$, except possibly when $a=b=\frac12$ and $E-\frac12$ is a nonzero nilpotent operator.
\end{theorem}

\begin{proof}
Extend scalars to $\Kb$, as in the proof of Theorem~\ref{thm:trace}. By Lemma~\ref{lem:eigen} the minimal polynomial of $E$ divides $(2X-1)(X-a)(X-b)$. If $a,b,\frac12$ are pairwise distinct, $E$ is diagonalisable and every eigenvalue $\ne\frac12$ is a simple root of $Q$: Theorem~\ref{thm:trace} applies. If $a=b=\frac12$ and $E=\frac12$, then $\eta(u)=\tfrac12\tr\Lambda_u=0$, because $\Lambda_u$ is nilpotent ($N$ is Engel). Two cases remain to be treated, $a=\tfrac12\neq b$ and $a=b\neq\tfrac12$. Throughout, for $v\in N$ and an eigenvalue $c$ of $E$, we write $\Gamma_v=\pi_c\Lambda_v|_{N_c}$ when the index $c$ is clear from the context, and we use repeatedly that $\Gamma_vy=\pi_c(v\cdot y)=\Gamma_yv$ for $v,y\in N_c$ (commutativity).

\smallskip\noindent\emph{Case $a=\frac12\ne b$.} Then $s=\frac12+b$, $Q(E)=(E-\frac12)(E-b)$, and $N=N_{1/2}\oplus N_b$ (generalised eigenspaces), with $E=\frac12+J$ on $N_{1/2}$, $J^2=0$, and $E=b$ on $N_b$. Write $u=u_h+u_b$ ($u_h\in N_{1/2}$, $u_b\in N_b$). Then $w:=(2E-1)u=2Ju_h+(2b-1)u_b$ and $Ew=Ju_h+b(2b-1)u_b$, so that $(E\Lambda_u+\Lambda_uE-s\Lambda_u)w=(E-s)(u\cdot w)+u\cdot Ew$ equals
\begin{multline*}
2(E-s)(u\cdot Ju_h)+(2b-1)(E-s)(u\cdot u_b)+u\cdot Ju_h+b(2b-1)\,u\cdot u_b\\
=2(E-b)(u\cdot Ju_h)+(2b-1)(E-\tfrac12)(u\cdot u_b),
\end{multline*}
and \eqref{eq:deg2r4} becomes $(E-\frac12)(E-b)u^2+2(E-b)(u\cdot Ju_h)+(2b-1)(E-\frac12)(u\cdot u_b)=0$. Its $N_b$-component is $(2b-1)(b-\frac12)\pi_b(u\cdot u_b)=0$. Polarising as in the proof of Theorem~\ref{thm:trace}, we get $\pi_b(N\cdot N_b)=0$, that is, $\pi_b\Lambda_u|_{N_b}=0$ for every $u\in N$. In particular, $N_bN_b\subseteq N_{1/2}$. The $N_{1/2}$-component of the same identity is, with $E-\frac12=J$ and $E-b=(\frac12-b)+J$ on $N_{1/2}$,
\[
(\tfrac12-b)J\pi_h(u^2)+2(\tfrac12-b)\pi_h(u\cdot Ju_h)+2J\pi_h(u\cdot Ju_h)+(2b-1)J\pi_h(u\cdot u_b)=0 ,
\]
where $\pi_h=\pi_{1/2}$. Using $\pi_h(u^2)=\Gamma_{u_h}u_h+2\Gamma_{u_b}u_h+u_b^2$, $\pi_h(u\cdot Ju_h)=\Gamma_{u_h}Ju_h+\Gamma_{u_b}Ju_h$ and $\pi_h(u\cdot u_b)=\Gamma_{u_b}u_h+u_b^2$ (with $\Gamma_v=\pi_h\Lambda_v|_{N_{1/2}}$), the terms $J\Gamma_{u_b}u_h$ cancel and we obtain, separating the parts of bidegree $(2,0)$, $(1,1)$ and $(0,2)$ in $(u_h,u_b)$:
\begin{align}
(\tfrac12-b)J\Gamma_{u_h}u_h+2(\tfrac12-b)\Gamma_{u_h}Ju_h+2J\Gamma_{u_h}Ju_h&=0,\label{eq:I}\\
\bigl((\tfrac12-b)+J\bigr)\Gamma_{u_b}J&=0\quad\text{on }N_{1/2},\label{eq:II}
\end{align}
(and $(b-\frac12)J(u_b^2)=0$, which we do not need). Since $(\frac12-b)+J$ is invertible, \eqref{eq:II} gives $\Gamma_{u_b}J=0$. Now $\tr\Lambda_u=\tr \Gamma_u+\tr(\pi_b\Lambda_u|_{N_b})=\tr \Gamma_u$, so $\tr \Gamma_v=0$ for all $v\in N$, and
\[
\eta(u)=\tr\bigl((\tfrac12+J)\Gamma_u\bigr)+b\tr(\pi_b\Lambda_u|_{N_b})=\tr(J\Gamma_{u_h})+\tr(J\Gamma_{u_b})=\tr(J\Gamma_{u_h})+\tr(\Gamma_{u_b}J)=\tr(J\Gamma_{u_h}).
\]
Polarising \eqref{eq:I} ($u_h\mapsto u_h+tv$, coefficient of $t$) and using $\Gamma_vu_h=\Gamma_{u_h}v$, $\Gamma_vJu_h=\Gamma_{Ju_h}v$, we get the operator identity on $N_{1/2}$
\[
2(\tfrac12-b)J\Gamma_{u_h}+2(\tfrac12-b)\Gamma_{Ju_h}+2(\tfrac12-b)\Gamma_{u_h}J+2J\Gamma_{Ju_h}+2J\Gamma_{u_h}J=0 .
\]
Taking traces, with $\tr \Gamma_{Ju_h}=0$ and $\tr(J\Gamma_{u_h}J)=\tr(J^2\Gamma_{u_h})=0$, and writing $\varphi(v)=\tr(J\Gamma_v)$ for $v\in N_{1/2}$: $2(\frac12-b)\varphi(u_h)+\varphi(Ju_h)=0$. Applied to $Ju_h$ this gives $2(\frac12-b)\varphi(Ju_h)=0$, so $\varphi(Ju_h)=0$ and then $\varphi(u_h)=0$. Hence $\eta=0$.

\smallskip\noindent\emph{Case $a=b\ne\frac12$.} Then $Q=(X-a)^2$, $s=2a$, and $N=N_a\oplus N_{1/2}$ with $E=a+J$ on $N_a$, $J^2=0$, and $E=\frac12$ on $N_{1/2}$ (if $E$ is diagonalisable, $J=0$). Write $u=u_a+u_h$. Then $w=(2E-1)u=(2a-1)u_a+2Ju_a$, $Ew=a(2a-1)u_a+(4a-1)Ju_a$, and \eqref{eq:deg2r4} becomes
\[
(E-a)^2u^2+(2a-1)(E-a)(u\cdot u_a)+(2E-1)(u\cdot Ju_a)=0 .
\]
Its $N_{1/2}$-component is $(\frac12-a)^2\bigl[\pi_h(u^2)-2\pi_h(u\cdot u_a)\bigr]=0$, i.e.\ $\pi_h(u_h^2)=\pi_h(u_a^2)$ for all $u$. The two sides depend on independent variables $u_h$ and $u_a$, so both vanish. Polarising (recall $\operatorname{char}\K\ne2$), we get $N_{1/2}N_{1/2}\subseteq N_a$ and $N_aN_a\subseteq N_a$. Its $N_a$-component is, with $\Gamma_v=\pi_a\Lambda_v|_{N_a}$,
\[
(2a-1)J\Gamma_uu_a+(2a-1)\Gamma_uJu_a+2J\Gamma_uJu_a=0 .
\]
The part bilinear in $(u_h,u_a)$ gives the operator identity $(2a-1)J\Gamma_{u_h}+(2a-1)\Gamma_{u_h}J+2J\Gamma_{u_h}J=0$ on $N_a$, whose trace yields $2(2a-1)\tr(J\Gamma_{u_h})=0$. The part quadratic in $u_a$, polarised as before, gives the operator identity $2(2a-1)J\Gamma_{u_a}+(2a-1)\Gamma_{Ju_a}+(2a-1)\Gamma_{u_a}J+2J\Gamma_{Ju_a}+2J\Gamma_{u_a}J=0$ on $N_a$. Since $N_aN_a\subseteq N_a$, $\Lambda_v$ preserves $N_a$ for $v\in N_a$ and $\Gamma_v=\Lambda_v|_{N_a}$ is nilpotent, so $\tr \Gamma_{Ju_a}=0$; taking traces, $3(2a-1)\psi(u_a)+2\psi(Ju_a)=0$ with $\psi(v)=\tr(J\Gamma_v)$, $v\in N_a$; applied to $Ju_a$ this gives $\psi(Ju_a)=0$, hence $\psi(u_a)=0$. Finally, $\pi_h\Lambda_{u_h}|_{N_{1/2}}=0$ (as $N_{1/2}N_{1/2}\subseteq N_a$), so $\tr(\pi_a\Lambda_{u_h}|_{N_a})=\tr\Lambda_{u_h}=0$; and $\pi_h\Lambda_{u_a}|_{N_{1/2}}$ is the operator induced by $\Lambda_{u_a}$ on $N/N_a$, whose trace is $\tr\Lambda_{u_a}-\tr(\Lambda_{u_a}|_{N_a})=0$. Therefore
\[
\eta(u)=a\bigl[\tr(\Lambda_{u_a}|_{N_a})+\tr(\pi_a\Lambda_{u_h}|_{N_a})\bigr]+\tr(J\Gamma_{u_a})+\tr(J\Gamma_{u_h})+\tfrac12\tr(\pi_h\Lambda_u|_{N_{1/2}})=0 .\qedhere
\]
\end{proof}

\begin{remark}
In rank $4$ the weight-zero ideal satisfies $u^4=0$. By \cite[Theorem~1]{GF08}, a commutative algebra over a field of characteristic $\ne2,3$ with $u^4=0$ satisfies $L_u^{10}=0$. It follows that the Engel hypothesis in Theorem~\ref{thm:rank4} is automatic when $\operatorname{char}\K\ne2,3$ (in dimension at most $4$ it also follows from \cite{EL07,EL08} for $\operatorname{char}\K\ne2$). The nilpotence of $L_u$ in this setting had been conjectured in \cite{CHL02}.
\end{remark}

\subsection{An operator identity and small dimensions}
Differentiating the train relation gives an identity which localises the ``wild'' eigenvalues of $M_x$.

\begin{proposition}\label{prop:dagger}
Let $A$ be a principal train algebra with principal train polynomial $X(X-1)Q(X)$, where $Q=\sum_kq_kX^k$. For every $x\in\Ho$,
\begin{equation}\label{eq:dagger}
(2M_x-1)\,Q(M_x)=-\sum_kq_k\Bigl(\sum_{i+j=k-1}M_x^{\,i}\,\Lambda_{M_x^{\,j}d(x)}\Bigr)\qquad\text{on }N .
\end{equation}
Consequently, with $f=(2X-1)Q$ and $C(x)=\K[M_x]d(x)$, the generalised eigenspace of $M_x$ for every eigenvalue which is not a root of $f$ is contained in the $M_x$-submodule generated by $N\cdot C(x)$, hence in $\K[M_x]N^2$.
\end{proposition}

\begin{proof}
For $v\in N$ and $t\in\K$ we have $M_{x+tv}=M_x+t\Lambda_v$ and $d(x+tv)=d(x)+t(2M_x-1)v+t^2v^2$. The coefficient of $t$ in $Q(M_{x+tv})d(x+tv)=0$ is
\[
Q(M_x)(2M_x-1)v+\sum_kq_k\sum_{i+j=k-1}M_x^i\Lambda_vM_x^jd(x)=0,
\]
and $\Lambda_vM_x^jd(x)=v\cdot M_x^jd(x)=\Lambda_{M_x^jd(x)}\,v$. The right-hand side of \eqref{eq:dagger} maps $N$ into $\sum_iM_x^i(N\cdot C(x))$; on a generalised eigenspace for an eigenvalue $\mu$ with $f(\mu)\ne0$ the operator $f(M_x)$ is invertible, so that eigenspace is contained in the image.
\end{proof}

By Proposition~\ref{prop:lyubich-basic}(i), the vanishing of the trace form $\eta$ is necessary for the Lyubich property. In dimension at most~$6$ it is also sufficient. The characteristic polynomial of $M_x$ then has so few free coefficients that they are all governed by $\tr M_x^2$ and $\tr M_x^3$, hence by $\eta$. In the last case, the identity \eqref{eq:dagger}, taken under the trace, supplies the relations that are missing.

\begin{proposition}\label{prop:dim6}
Assume $\operatorname{char}\K\ne3$.
Let $A$ be a principal train algebra with Engel weight-zero ideal and $\dim A\le6$. Then $A$ is a train algebra in the sense of Lyubich if and only if $\eta=0$.
\end{proposition}

\begin{proof}
``Only if'' is Proposition~\ref{prop:lyubich-basic}(i). Conversely, assume $\eta=0$. With $U$, $C(x)$ and $\bar\chi_x$ as in the proof of Proposition~\ref{prop:lyubich-basic}(iii), $\det(\lambda-M_x)=Q(\lambda)\bar\chi_x(\lambda)$ on $U$, with $\deg\bar\chi_x=n-\delta$ and $n=\dim N\le5$. If the rank is $\le3$, $A$ is special train by \cite[Theorem~3.32]{WB80} (which requires only $\operatorname{char}\K\ne2$; see also \cite{Abr76}), hence a train algebra in the sense of Lyubich. Indeed, the powers $N^{\langle k\rangle}$ are ideals of $A$, $\Lambda_uN^{\langle k\rangle}\subseteq N^{\langle k+1\rangle}$ and $N$ is nilpotent, so $M_x=E+\Lambda_u$ acts as $E$ on each quotient $N^{\langle k\rangle}/N^{\langle k+1\rangle}$ and $\det(\lambda-M_x)=\det(\lambda-E)$ for all $x\in\Ho$. 

\smallskip
\noindent Now, if $n-\delta\le1$ we conclude by Proposition~\ref{prop:lyubich-basic}(iii) and ~(iv). If $n-\delta=2$, $\bar\chi_x=\lambda^2-\sigma\lambda+\theta(x)$ with $\sigma=\tr E-(\text{sum of roots of }Q)$ constant, and $\theta(x)$ is determined by $e_2(M_x)=\frac12\bigl((\tr M_x)^2-\tr M_x^2\bigr)=e_2(E)-\eta(u)$, which is constant; so $\det(\lambda-M_x)$ is constant on $U$, hence on $\Ho$. The only remaining case is $n=5$, $\delta=2$ (rank $4$, $Q=X^2-sX+p$). Then $\bar\chi_x$ is a monic cubic with constant trace whose two remaining coefficients are determined by $\tr M_x^2$ and $\tr M_x^3$. Taking traces in \eqref{eq:dagger} and using $\tr\Lambda_v=0$, $\tr(\Lambda_u\Lambda_v)=0$ (Engel) we get
\[
\tr\bigl[(2M_x-1)Q(M_x)\bigr]=-\tr\bigl(M_x\Lambda_{d(x)}\bigr)=-\eta(d(x)) .
\]
The left-hand side equals $2\tr M_x^3-(2s+1)\tr M_x^2+(2p+s)\tr M_x-np$, and with $M_x=E+\Lambda_u$, $\tr M_x=\tr E$, $\tr M_x^2=\tr E^2+2\eta(u)$, $\tr M_x^3=\tr E^3+3\tr(E^2\Lambda_u)+3\tr(E\Lambda_u^2)$; the right-hand side is $-\eta(d_0)-\eta((2E-1)u)-\eta(u^2)$. Comparing homogeneous components in $u$:
\[
6\tr(E\Lambda_u^2)=-\eta(u^2),\qquad 6\tr(E^2\Lambda_u)+2\eta(Eu)=(4s+3)\eta(u).
\]
If $\eta=0$ these give $\tr(E\Lambda_u^2)=\tr(E^2\Lambda_u)=0$, so $\tr M_x^2=\tr E^2$ and $\tr M_x^3=\tr E^3$ are constant, and again $\det(\lambda-M_x)$ is constant on $U$, hence on $\Ho$.
\end{proof}

\begin{corollary}\label{cor:dim6}
Assume $\operatorname{char}\K\ne3$. Let $A$ be a principal train algebra of rank $4$ and dimension at most $6$, whose weight-zero ideal $N$ is Engel, and which is not a train algebra in the sense of Lyubich. Then either $A$ has no idempotent of weight one, or its principal train polynomial is $X(X-1)(X-\frac12)^2$ and $L_e|_N-\frac12$ is a nonzero nilpotent operator for every idempotent $e$ of weight one.
\end{corollary}

\begin{proof}
Combine Proposition~\ref{prop:dim6} with Theorem~\ref{thm:rank4}.
\end{proof}

\subsection{Guzzo's embedding algebras and the Engel problem}
For a commutative algebra $N$ and $r\in\K$ let $[N,h_r]=\K e\oplus N$ with $e^2=e$, $eu=ru$ ($u\in N$) and the product of $N$ retained. This is Guzzo's construction \cite{Guz94}, which contains Abraham's algebras \cite{Abr76} (for $N$ Suttles's algebra and $r\in\{1,\tfrac12\}$).

\begin{proposition}\label{prop:guzzo}
Let $A=[N,h_r]$.
\begin{enumerate}[label=(\roman*)]
\item $A$ is a principal train algebra if and only if $N$ is right-nil. More specifically, if $u^s=0$ for all $u\in N$, then $A$ satisfies \eqref{eq:T} with the polynomial $X(X-1)(X-r)^{s-1}$.
\item $A$ is a train algebra in the sense of Lyubich if and only if $N$ is Engel. In this case, $N$ is automatically right-nil, since $u^{k+1}=\Lambda_u^ku$.
\end{enumerate}
\end{proposition}

\begin{proof}
(i) If $A$ satisfies \eqref{eq:T} of degree $m$, then $u^m=0$ for $u\in N$ by \eqref{eq:Thom}. Conversely, for $x=e+u$ we have $M_x=r+\Lambda_u$ and $d(x)=(2r-1)u+u^2$, so $(M_x-r)^{s-1}d(x)=\Lambda_u^{s-1}\bigl((2r-1)u+u^2\bigr)=(2r-1)u^s+u^{s+1}=0$, and Lemma~\ref{lem:train} gives \eqref{eq:T} with $Q=(X-r)^{s-1}$. \\
(ii) $\chi_{L_x}(\lambda)=(\lambda-1)\det(\lambda-r-\Lambda_u)$ for $x=e+u$. This is independent of $u$ if and only if $\det(\lambda-\Lambda_u)=\lambda^n$ for all $u$, i.e.\ if and only if every $\Lambda_u$ is nilpotent; and $\Lambda_u=L_u|_N$.
\end{proof}

\begin{corollary}\label{cor:engel}
If every principal train algebra over $\K$ is a train algebra in the sense of Lyubich, then every finite-dimensional commutative right-nilalgebra over $\K$ is Engel. More precisely, a finite-dimensional commutative right-nilalgebra $N$ which is not Engel yields, for every $r\in\K$, a principal train algebra $[N,h_r]$ of dimension $\dim N+1$ which is not a train algebra in the sense of Lyubich.
\end{corollary}

Right-nilalgebras of dimension $\le4$ are nilpotent \cite{EL07,EL08}, and those of right nilindex 4 are Engel \cite{GF08}, in characteristic $\ne2,3$. Hence a non-Engel right-nilalgebra $N$ would have dimension $\ge5$ and right nilindex 
$\geq 5$, and the resulting algebra $[N,h_r]$ would have dimension $\ge6$. Suttles's algebra is Engel (see \cite[Prop.~5.2(iii)]{PZ1}), so that, by Proposition~\ref{prop:guzzo}, the algebras $[N,h_r]$ with $N$ Suttles's algebra (and any $r\in\K$), in particular Abraham's two algebras ($r=1$ and $r=\frac12$), are train algebras in the sense of Lyubich. The other examples of \cite{PZ1} are train algebras in the sense of Lyubich by direct computation (see \cite[Table~1]{PZ1}).

\section{Questions}
We conclude with three open questions suggested by the results above.
\begin{question}
\label{q:ltrain}
Is every principal train algebra a train algebra in the sense of Lyubich?
\end{question}

 By \cite[Corollary~4.1]{PZ1}, if  a counterexample exists, it must have dimension $\ge5$. By Corollary~\ref{cor:dim6}    (for $\operatorname{char}\mathbb K\neq3$), a counterexample of rank $4$ and dimension $\le6$ (with Engel weight-zero ideal) either has no idempotent of weight one or has principal  train polynomial $X(X-1)(X-\frac12)^2$ with $L_e|_N$ non-semisimple. As we have discussed in the Introduction, this question is closely related to the following: {\em Is every finite-dimensional
commutative right-nilalgebra Engel?} 

\begin{question}
Theorem~\ref{thm:existence} describes the idempotents of weight one when $1$ is a simple plenary train root (here $\operatorname{char}\K=0$). Is there a description when $1$ is a multiple root? 
\end{question}

By Example~\ref{ex:multiple} it cannot depend on $C_A$ alone. For $x=e+u\in\Ho$, with $e\in\Ho$ fixed, $x$ is idempotent if and only if $\Phi(u)=u$. When $1$ is a multiple root, the component of base $1$ of the plenary sequence of $x$ (in the sense of Lemma~\ref{lem:seq}) is a polynomial in $k$ which need not be constant; it is constant when $x$ is idempotent. Can the idempotents of weight one be described as the zeros, in the locus where this component is constant, of a polynomial map built from the plenary sequences, in analogy with the defect $P$ of Theorem~\ref{thm:existence}?

\begin{question}
Theorem~\ref{thm:roots} bounds $a_1+\dots+a_n$ by $d=\max_k\deg\Phi^k$. Is there a bound for $d$ in terms of $\dim A$ and the rank? 
\end{question}

For locally finite polynomial maps in general, no such bound exists: already for $n=2$ the maps $\Phi: (x,y)\mapsto(x,y+x^m)$ satisfy $\Phi^k(x,y)=(x,y+kx^m)$, so $\max_k\deg\Phi^k=m$ is unbounded as $m$ varies.

\medskip\bigskip
\noindent\emph{Use of AI tools.} Parts of this work were developed with the assistance of AI systems, both for exploring candidate constructions and for computational verification. All statements and proofs have been checked by the authors, who carry full responsibility for this text.

\end{document}